\documentclass[reqno,11pt,letterpaper]{amsart}
\usepackage[T1]{fontenc}
\usepackage[utf8]{inputenc}
\usepackage{lmodern,mathtools,amssymb,amsthm,booktabs}
\usepackage[expansion=false]{microtype}
\usepackage[textwidth=449.55356pt,hcentering,vmargin=26mm,footskip=26pt,nohead]{geometry}
\usepackage[hidelinks,pdfencoding=auto,psdextra,bookmarksnumbered=true]{hyperref}
\hypersetup{pdftitle={Filtered Tensor Products of Lie Conformal Modules III: Internal Homs, Units and Duality},pdfauthor={Jos\'e I. Liberati}}
\makeatletter
\let\ps@firstpage\ps@plain
\makeatother
\allowdisplaybreaks[1]
\newtheorem{theorem}{Theorem}[section]
\newtheorem{lemma}[theorem]{Lemma}
\newtheorem{corollary}[theorem]{Corollary}
\newtheorem{proposition}[theorem]{Proposition}
\theoremstyle{definition}
\newtheorem{definition}[theorem]{Definition}
\newtheorem{example}[theorem]{Example}
\theoremstyle{remark}
\newtheorem{remark}[theorem]{Remark}
\numberwithin{equation}{section}
\newcommand{\C}{\mathbb C}
\newcommand{\Z}{\mathbb Z}
\newcommand{\Vir}{\operatorname{Vir}}
\DeclareMathOperator{\rank}{rank}
\DeclareMathOperator{\spanC}{span_{\C}}
\DeclareMathOperator{\Cur}{Cur}
\DeclareMathOperator{\Chom}{Chom}
\DeclareMathOperator{\Hom}{Hom}
\DeclareMathOperator{\End}{End}
\DeclareMathOperator{\Tor}{Tor}
\DeclareMathOperator{\id}{id}
\DeclareMathOperator{\ev}{ev}
\DeclareMathOperator{\gr}{gr}

\title{Filtered Tensor Products of Lie Conformal Modules III:\\
Internal Homs, Units and Duality}
\author{Jos\'e I. Liberati}
\address{CIEM, CONICET, Medina Allende y Haya de la Torre, Ciudad Universitaria, 5000 C\'ordoba, Argentina}
\email{joseliberati@gmail.com}
\date{December 30, 2026}

\begin{document}

\begin{abstract}
We classify the units for the filtered tensor product of Lie
conformal modules on a class of finite-rank modules defined by
saturation of the filtration. The initial level of a unit is a
finite-dimensional commutative algebra. Its multiplication, together
with the action of the Lie conformal algebra on the unit, determines
a largest full subcategory with that unit. There the filtered product
is the ordinary balanced tensor product on initial levels, and
dualizability is equivalent to projectivity over the initial algebra.
We determine all unit data for the Virasoro conformal algebra with
the basis filtration assigning degree two to $L$.
The filtered conformal dual is represented internally by the dualizing
object given by the conformal dual of the unit. This gives a
factorization of scalar evaluation even in nonrigid examples.
We also construct the right adjoint at a fixed lower filtration bound,
prove coherence after saturation under a generation hypothesis, and
exhibit a difference between finite and infinite rank for dinatural
maps in the direction opposite to scalar evaluation.
\end{abstract}

\maketitle

\section{Introduction}\label{sec:intro}

A universal property for bilinear intertwining operators determines
a product of two modules. To recover a monoidal category one has to
know which trilinear operations this product can represent and which
object can serve as a unit. For the filtered product of Lie conformal
modules these questions are already distinct for familiar free
modules. For example, take the adjoint module of the general conformal
algebra $R=gc_1$ with the basis filtration
assigning $x^r$ degree $r+1$. Write $\boxtimes$ for the
filtered product with lower bound one. We will prove that
\[
 (R\boxtimes R)\boxtimes R\simeq R^{\oplus4}
                   \simeq R\boxtimes(R\boxtimes R).
\]
Nevertheless, no map in either direction implements the prescribed
change of variables on universal operators. A polynomial independent of one
parameter would have to acquire a nonzero linear term in that parameter
(Corollary~\ref{o:obstructions}).

There is a second issue even when the change of parentheses works.
Write $H=\C[\partial]$. For the Virasoro conformal algebra let
$M_{\Delta,\alpha}=Hu$ with $L_\lambda u=(\partial+\alpha+\Delta\lambda)u$,
and put $u$ in degree one. The conformal dual of the product of
$M_{\Delta,\alpha}$ and $M_{\Delta',\beta}$ has weight
$2-\Delta-\Delta'$. The product of their conformal duals has weight
$1-\Delta-\Delta'$. As we show in Theorem~\ref{t:weights}, changing
the filtrations on the duals and the lower bound on their product
cannot remove the discrepancy. Its explanation involves the unit.
In the category of Part~II containing these modules the unit is
$M_{1,0}$, whereas its conformal dual is $M_{0,0}$. These objects
represent two different duality functors.

\subsection{Background}

For the conformal Hom and the contragredient action we use the
conventions of
\cite[Remark~6.1]{Kac} and the purely even one-variable instance of
\cite[Definition~3.6]{CCK}. For works cited with an arXiv link,
numbered references are to that version. The construction
$\Chom(M^{*c},N)$ in \cite{Kac}, where $M^{*c}$ denotes the
conformal dual, is a different tensor construction. Even for the zero
algebra and two copies of $H$ with generators in degree one, that
Hom consists of arbitrary polynomials in the conformal parameter
with coefficients in $H$. Translation on the Hom is minus the
parameter, giving infinite $H$-rank. The filtered product at bound
one has rank one, since a universal value on those generators must
be constant. The order bound in the universal property has direct
consequences for both adjunction and duality.

Multilinear operations and their substitution are part of the
pseudotensor formalism for Lie pseudoalgebras \cite[\S3]{BDK}.
For ordinary multicategories the relation between representability
and monoidal structure is developed in \cite{Hermida}. The skew
version of this relation is studied in \cite{BL}. Here we represent
operations separately in each positive arity. Substitution gives
canonical surjections from a common representing object to the
iterated products. Whether these maps can be inverted is a question
about the imposed filtration bounds. In particular the existence of
the canonical associator in one direction on \emph{all} ordered
triples already forces the other direction by symmetry.

A related question in the theory of associative conformal algebras
is the existence of a conformal identity, as defined by Retakh
\cite[Definition~3.1]{Retakh}. A tensor unit gives rise to such an
identity under the hypotheses of our reconstruction theorem. The
converse requires control of the universal map to the algebra. For
example, a free current algebra of rank two can have a conformal
identity while its filtered tensor square has rank four. We explain
this distinction after Theorem~\ref{t:unit}.

Part~I \cite{I} constructed the quotient representing filtered
intertwining operators and computed products of current and
Virasoro modules, including extensions of the type studied in
\cite{CKW}. Part~II \cite{II} identified the full kernels that
control reassociation and established the pentagon under the
corresponding descent conditions. It also gave a sufficient
generation condition, denoted by \eqref{eq:D} below, and exhibited
units for two particular subcategories. In this paper we ask which
actions and which product are forced by the existence of a unit.
We give the coefficient constructions and proofs needed here,
including the full-kernel criterion \eqref{o:criterion}.

\subsection{The unit and its two dualities}

Normalize the filtration by $F_0X=0$. Enlarge each $F_iX$, $i\ge1$,
by admitting $u$ as soon as a nonzero polynomial multiple
$P(\partial)u$ belongs to $F_{i+\deg P}X$. Denote the resulting
module by $SX$ and its levels by $F'_iX$. Saturating either
input preserves the product and its universal polynomial. We work first with the
full subcategory $\mathcal S$ on which $X=HF'_1X$.
It is closed under $\boxtimes$ and admits coherent canonical
associators. Neither $\mathcal S$ nor its finite part can have a
unit, since they contain nonzero torsion modules annihilated by
every product.

Our main results, Theorems~\ref{t:unit} and~\ref{t:sector},
concern nonzero full replete subcategories of $\mathcal S$ of
finite $H$-rank, closed under the product and admitting a unit $E$
for the canonical constraints. We call these \emph{unital sectors}.
The initial level $A=F_1E$ is a commutative unital algebra over
$\C$. For every object $X$ in the sector, $U=F_1X$ is an $A$-module
and the isomorphisms of filtered $H$-modules
\[
 X\simeq H\otimes_\C U,\qquad
 X\boxtimes Y\simeq H\otimes_\C\big(U\otimes_A F_1Y\big)
\]
are canonical. In particular freeness and the form of the filtration
are conclusions. On $U$ the conformal action must have the form
\[
      a_\lambda u=(\partial+\lambda)b_a(\lambda)u+C_a^U(\lambda)u,
        \qquad b_a(\lambda)\in A[\lambda].
\]
The coefficient of $\partial$ is common to the whole sector.
The remaining operator satisfies a Leibniz identity for the
derivation-valued polynomial $D_a=C_a^A$. A key step is to show that
the smallest unital subalgebra $A_0$ containing the coefficients
of all $b_a$ and stable under the coefficients of $D$ equals $A$.
In fact, the first product computation gives a tensor product over
$A_0$. The unit isomorphism then forces the equality $A_0=A$.

Conversely, explicit equations on $(A,b,D)$ give the largest sector
with the prescribed unit, denoted by $\mathcal U(A,b,D)$.
Inclusions among these sectors correspond contravariantly to
surjections of the data. For $\Cur\mathfrak g$ with $\mathfrak g$ finite-dimensional
and the basis filtration placing $\mathfrak g$ in degree one, the
unique largest unital sector is equivalent, via the initial level,
to the category of finite-dimensional representations of $\mathfrak g$.
For Virasoro with the basis filtration assigning degree two to $L$,
there are units of arbitrarily large finite rank. Their classification gives a scalar factor, a square-zero extension
determined by a cyclic linear operator, or the product of the two
(Theorem~\ref{r:vir-units}). There is no inclusion-maximal sector
for Virasoro if one allows the unit to vary.

In $\mathcal U(A,b,D)$ the internal Hom $[X,Y]$ has initial level
$\Hom_A(F_1X,F_1Y)$. An object is dualizable exactly when $F_1X$
is projective over $A$. The entire sector is rigid exactly when
$A$ is reduced, and is a tensor category in the sense of
\cite{EGNO} exactly when the unit has rank one. Even in the
nonrigid case the filtered conformal dual $X_1^*$ is $[X,E_1^*]$.
Thus $E_1^*$ is a dualizing object in the sense of
\cite[Definitions~0.1 and~0.3]{BD}. The scalar pairing factors through
evaluation into $E_1^*$, followed by a map to the trivial module
$\C$ with zero translation. For the Virasoro modules above the
categorical dual has weight $2-\Delta$ and the conformal dual has
weight $1-\Delta$.

\subsection{The ambient category}

Sections~\ref{sec:binary}--\ref{sec:operations} develop the binary
presentation, saturation and the higher operations. Our examples
use the polynomial coordinates of \cite[(1.1)]{BKL} for $gc_1$.
Section~\ref{sec:adjoints} constructs the right adjoint by requiring
the lower bound to hold after every word of modes and translations.
It also identifies the internal Hom on $\mathcal S$. Section~\ref{sec:dual}
shows that replacing either input of finite rank by its filtered
bidual leaves the filtered tensor product unchanged,
describes the dual of a product by annihilators and gives the exact
condition for scalar evaluation to descend. Dinatural maps in the
reverse direction vanish on the full category. For $gc_1$ there are
two linearly independent families on the full subcategory of finite rank
(Theorems~\ref{t:vanishing} and~\ref{d:finitefamily}).
Sections~\ref{sec:units} and~\ref{sec:rigidity} prove the
classification and the duality results. Throughout, finite rank and
finite generation over $H$ are distinguished.

\section{Anchors, strict maps and the binary product}\label{sec:binary}

\subsection{Conventions}
All vector spaces and unmarked tensor products are over $\C$.
Put $H=\C[\partial]$. Rank means dimension after extension of scalars
to $\C(\partial)$. A finite module is finitely generated over $H$.
For a vector space $W$, write $W[\gamma]$ and $W[[\gamma]]$ for
polynomials and formal power series with coefficients in $W$.
The coefficient of order $n$ is the multiplier of $\gamma^n/n!$.
All parameters commute.

Let $R$ be a Lie conformal algebra. Thus $R$ is an $H$-module with a
bilinear bracket $[a_\lambda b]\in R[\lambda]$ satisfying
\begin{align*}
 [(\partial a)_\lambda b]&=-\lambda[a_\lambda b],&
 [a_\lambda(\partial b)]&=(\partial+\lambda)[a_\lambda b],\\
 [a_\lambda b]&=-[b_{-\lambda-\partial}a],&
 [a_\lambda[b_\mu c]]-[b_\mu[a_\lambda c]]
   &=[[a_\lambda b]_{\lambda+\mu}c].
\end{align*}
A substitution involving $\partial$ is performed after the indicated
operation has been evaluated, with $\partial$ acting on its output.
An $R$-module $M$ is an $H$-module with bilinear action
$a_\lambda u=\sum_{n\ge0}\lambda^n a_{(n)}u/n!\in M[[\lambda]]$
satisfying
\begin{gather*}
 (\partial a)_\lambda u=-\lambda a_\lambda u,\qquad
 a_\lambda(\partial u)=(\partial+\lambda)a_\lambda u,\\
 a_\lambda(b_\mu u)-b_\mu(a_\lambda u)=[a_\lambda b]_{\lambda+\mu}u.
\end{gather*}
In this convention, used in \cite{I,II}, actions may be formal.
A module is \emph{conformal} if $a_\lambda u$ is polynomial for each
$a,u$. Morphisms of $R$-modules are $H$-linear and commute with all modes.
An $R$-submodule is stable under $\partial$ and every mode.

Filtrations are increasing, exhaustive and indexed by $\Z$.
Fix a filtration on $R$. For a filtered $R$-module require
\begin{equation}\label{eq:levels}
 \partial F_iM\subseteq F_{i+1}M,\qquad
 (F_s R)_{(n)}F_iM\subseteq F_{s+i-n-1}M\qquad(n\ge0).
\end{equation}
We require these conditions also of $R$ with its adjoint action.
Filtered maps preserve levels. A map $f:M\to N$ is strict if
$f(F_iM)=f(M)\cap F_iN$ for all $i$. Submodules and quotients have the
intersection and image filtrations, respectively, unless specified.
A filtration given by degrees $d_j$ on generators $u_j$ has levels
$\spanC\{\partial^k u_j:d_j+k\le i,\ k\ge0\}$. We call this a
\emph{basis filtration} when the generators are an $H$-basis.

Let $\mathcal C_p$ denote the category of filtered $R$-modules with
$F_{p-1}M=0$ and filtered $R$-maps. Such modules are conformal by
\eqref{eq:levels}. An anchor $p$ of $M$ specifies membership in
$\mathcal C_p$. It does not require $F_pM\ne0$. A morphism
$(p,M)\to(p',M')$ in the anchored category is an $R$-map taking
$F_iM$ into $F_{i+p'-p}M'$. Normalization
\[
 F_i(\Sigma_p M)=F_{i+p-1}M
\]
is an equivalence with $\mathcal C_1$. Indeed, the two conditions on
morphisms agree exactly, and the identity on the underlying module
gives an anchored isomorphism to its normalization with anchor one.
The condition used in Part~II is
\begin{equation*}\tag{D}\label{eq:D}
                   M/HF_pM\text{ is a torsion }H\text{-module}.
\end{equation*}
Here $HF_pM$ need not be stable under the modes. After normalization,
write $\mathcal D$ for the full subcategory satisfying \eqref{eq:D}.

\subsection{A coefficient presentation}
We give the construction of \cite[\S\S2,5]{I} in the form needed
for formal intermediate modules. A filtered formal intertwining
operator from $M,N$ to $W$ is a bilinear map
$I_\gamma:M\times N\to W[[\gamma]]$ satisfying
\begin{gather}
 I_\gamma(\partial u,v)=-\gamma I_\gamma(u,v),\qquad
 I_\gamma(u,\partial v)=(\partial+\gamma)I_\gamma(u,v),
                                      \label{eq:translations}\\
 a_\lambda I_\gamma(u,v)=I_{\gamma+\lambda}(a_\lambda u,v)
                          +I_\gamma(u,a_\lambda v),
                                      \label{eq:intertwining}\\
 I_{(n)}(F_iM,F_jN)\subseteq F_{i+j-n-1}W.
                                      \label{eq:bound}
\end{gather}
A filtered intertwining operator has a conformal target and
polynomial values. If $W\in\mathcal C_h$, the bound makes the operator polynomial
of degree at most $i+j-h-1$ on these inputs. We use
$\deg 0=-\infty$. Every substitution of formal parameters above is
finite at a fixed multi-index.

Take $\mathcal F_0(M,N)=\C[t]\otimes M\otimes N$, with diagonal
translation on the last two factors. In the notation
$u\otimes_\gamma v=\sum_{n\ge0}\gamma^n(t^n\otimes u\otimes v)/n!$,
give this space the action \eqref{eq:intertwining} for $\otimes_\gamma$.
Let $\mathcal F_1(M,N)$ be its quotient by the span of the coefficients of
$(\partial u)\otimes_\gamma v+\gamma(u\otimes_\gamma v)$.
Write $x_n(u,v)$ for the class of $t^n\otimes u\otimes v$, with
$x_{-1}=0$. The formal series of classes is denoted by
$u\boxtimes_\gamma v$ before a bound is imposed. Give it the
coefficient filtration
\begin{equation}\label{eq:coefficient-level}
 F_d\mathcal F_1=
 \spanC\{x_n(u,v):u\in F_iM,\ v\in F_jN,\ i+j-n-1\le d\}.
\end{equation}

\begin{proposition}[Binary representation]\label{p:binary}
The module $\mathcal F_1(M,N)$ represents filtered formal
intertwining operators. For $h\in\Z$ put
\begin{equation}\label{eq:binary}
 K_h(M,N)=\langle F_{h-1}\mathcal F_1(M,N)\rangle_R,\qquad
 T_h(M,N)=\mathcal F_1(M,N)/K_h(M,N),
\end{equation}
where the brackets mean generation as an $R$-submodule. The
polynomial $u\boxtimes_\gamma^h v$ of quotient classes represents
filtered intertwining operators into objects of $\mathcal C_h$.
In both cases the coefficients span the representing module over
$\C$. If $M,N$ are finite, $T_h(M,N)$ is finite.
\end{proposition}
\begin{proof}
On the raw symbols, the two translation identities for the action
follow from diagonal translation. In the commutator of two actions
the terms acting on different entries cancel, since the parameter
shifts commute. The two remaining commutators act by the bracket
at the sum of the parameters, with this sum added to $\gamma$
in the first entry. Thus the raw action satisfies Jacobi.
Writing $j_\gamma(u,v)$ for the relation, its translate is
$j_\gamma(\partial u,v)+j_\gamma(u,\partial v)$ and its image under
$a_\lambda$ is $j_{\gamma+\lambda}(a_\lambda u,v)+j_\gamma(u,a_\lambda v)$.
Consequently the quotient has the formulas
\begin{align}
 x_n(\partial u,v)&=-n x_{n-1}(u,v),\qquad
 x_n(u,\partial v)=\partial x_n(u,v)+n x_{n-1}(u,v),
                                      \label{eq:xtranslation}\\
 a_{(m)}x_n(u,v)&=\sum_{i=0}^m\binom mi x_{n+m-i}(a_{(i)}u,v)
                         +x_n(u,a_{(m)}v).\label{eq:xaction}
\end{align}
Each term in the action for $a\in F_sR$ raises the assigned level
by at most $s-m-1$. Diagonal translation raises it by at most one.
Sending $x_n(u,v)$ to $I_{(n)}(u,v)$ gives a well-defined filtered
map precisely under \eqref{eq:translations}--\eqref{eq:bound}.
In a target with $F_{h-1}W=0$ its kernel contains the generators
of $K_h$, hence all of $K_h$. Conversely the quotient belongs to
$\mathcal C_h$ and the operator into it is polynomial by the bound.
Finally, on finite generating sets only finitely many indices survive,
and \eqref{eq:xtranslation} expresses all coefficients in their
$H$-span.
\end{proof}

\begin{lemma}[Free inputs]\label{l:free}
For $M,N$ free on $(u_i),(v_j)$, the $x_n(u_i,v_j)$, $n\ge0$,
form an $H$-basis of $\mathcal F_1$. Basis filtrations of degrees
$d_i,e_j$ give these elements degrees $d_i+e_j-n-1$.
\end{lemma}
\begin{proof}
Take a free $H$-module on symbols $c_{ijn}$ of the displayed degrees.
Extend $\sum_n c_{ijn}\gamma^n/n!$ from $u_i,v_j$ to their translates
using the multipliers $-\gamma,\partial+\gamma$. This gives a filtered
$H$-linear inverse to the map $c_{ijn}\mapsto x_n(u_i,v_j)$ by the
defining relations, without any condition on the $R$-action.
\end{proof}

\subsection{Functoriality, torsion and exactness}
Write $u\boxtimes_{(n)}^h v$ for the image of $x_n(u,v)$ in
$T_h(M,N)$, the coefficient of order $n$ in $u\boxtimes_\gamma^h v$.
We also use $x_n(u,v)$ for this image when the quotient is specified.
The product of anchored objects is
\[
 (p,M)\boxtimes(q,N)=(p+q-1,T_{p+q-1}(M,N)).
\]
In particular, $\boxtimes$ in the normalized category means $T_1$.
We write $\boxtimes_\gamma$ for the corresponding polynomial when
the bound is understood. A pair of morphisms acts on each coefficient
through its two entries. The level displacement is the sum of the
two displacements, so generators of the lower kernel map into the
new lower kernel. This proves bifunctoriality and gives
\[
 T_1(\Sigma_p M,\Sigma_q N)
      \simeq \Sigma_{p+q-1} T_{p+q-1}(M,N)
\]
by equality of the shifted coefficient filtrations.
The map
\begin{equation}\label{eq:tau}
 \tau_{M,N}(u\boxtimes_\gamma^h v)=v\boxtimes_{-\gamma-\partial}^h u
\end{equation}
is a filtered isomorphism for every $h$. Indeed the substitution on
the right interchanges the two translation rules, and in the action
identity the output translation is shifted by $\lambda$. Thus the
two parameters on the right after the action on $v,u$ are respectively
$-\gamma-\partial$ and $-\gamma-\lambda-\partial$, as required for a
transposed operator. Each loss of one degree in the parameter costs at
most one output translation. This proves the filtration bound, and
transposing twice fixes all coefficients.

A conformal action kills the $H$-torsion of its module. If
$b(\partial)u=0$ with $b\ne0$, then
$b(\partial+\lambda)a_\lambda u=0$. The leading coefficient of $b$
is an invertible scalar, so multiplication by $b(\partial+\lambda)$
is injective on vector-valued polynomials, including those with
torsion coefficients. Applying the same argument to $b(-\gamma)$
and $b(\partial+\gamma)$ shows that every polynomial intertwining
operator kills torsion in either entry. With quotient filtrations
we consequently have
\begin{equation}\label{eq:killtor}
 T_h(M,N)\simeq T_h(M/\Tor_H M,N/\Tor_H N)
\end{equation}
for conformal inputs. Indeed, the descended operator respects levels
because each quotient level lifts to the corresponding input level.

For $s\in\Z$ let $\mathbf 1_s=\C\mathbf1$ be concentrated in degree $s$
with zero translation and zero action. Its tensor product with any
module is zero. In particular there is no left or right unit on
$\mathcal C_1$, on $\mathcal D$, or on their finite parts, all of which
contain $\mathbf1_1$ \cite[Proposition~6.9]{II}.

\begin{proposition}\label{p:exact}
The category $\mathcal C_1$ is additive with kernels, cokernels and
arbitrary direct sums. The product preserves direct sums, cokernels
and strict epimorphisms in each variable. It need not preserve strict
monomorphisms even between objects of $\mathcal D$.
\end{proposition}
\begin{proof}
Kernels, cokernels and direct sums of modules, with intersection,
quotient and direct sum filtrations, have their respective universal
properties because the induced maps preserve precisely those levels.
A strict epimorphism is a levelwise surjection, hence a cokernel of its
kernel. Intertwining operators from a direct sum in the first entry
are families of operators on the summands, since every input has
finite support. Operators on $X\times N$ vanishing on $f(X')\times N$
descend uniquely to operators on $(X/f(X'))\times N$, with the bound
inherited by lifting levels. The two preservation assertions follow
by Proposition~\ref{p:binary}. Equation~\eqref{eq:tau} treats the
second entry.

Let $R=0$ and $X=Hx$ with $F_0X=0$ and
$F_iX=\spanC\{x,\partial x,\ldots,\partial^i x\}$ for $i\ge1$.
The inclusion $H\partial x\to X$ is strict if $\partial x$ is a
basis vector of degree one in the source. Let $N=Hv$ with basis
degree one. Every operator to $W\in\mathcal C_1$ takes both
$(x,v)$ and $(\partial x,v)$ to constants. The first translation law
then forces both to vanish. Thus $X\boxtimes N=0$, whereas
$(H\partial x)\boxtimes N$ is free of rank one, since any vector of
$F_1W$ is an admissible constant on the basis pair. The three inputs
are generated over $H$ in level one.
\end{proof}

Even the identity of a trivial free module of basis degree two into
the same module of basis degree one is monic and epic without a
filtered inverse. Hence the ambient category is generally not abelian.

\subsection{The filtered conformal Hom}
We extend the filtered conformal Hom and currying of
\cite[Proposition~7.3 and Theorem~7.6]{I} to inputs with formal actions.
For filtered $N,W$, let $\Chom(N,W)$ consist of the $\C$-linear maps
$f_\gamma:N\to W[\gamma]$ with
$f_\gamma(\partial v)=(\partial+\gamma)f_\gamma(v)$.
Use the action of \cite[Remark~6.1]{Kac}
\begin{equation}\label{eq:hom-action}
 (\partial f)_\gamma=-\gamma f_\gamma,\qquad
 (a_\lambda f)_\gamma(v)=
      a_\lambda f_{\gamma-\lambda}(v)-f_{\gamma-\lambda}(a_\lambda v).
\end{equation}
Write $\Chom_{\rm filt}(N,W)$ for the union of the levels
\[
 F_i\Chom_{\rm filt}(N,W)=
 \{f\in\Chom(N,W): f_{(n)}(F_jN)\subseteq F_{i+j-n-1}W
                                      \text{ for all }j\in\Z,\ n\ge0\}.
\]

\begin{proposition}[Currying]\label{p:hom}
The formulas define a filtered, possibly formal, module on the union.
For $W\in\mathcal C_h$ there is a natural identification
\begin{equation}\label{eq:curry}
 \Hom_{\mathcal C_h}(T_h(M,N),W)
   \simeq\Hom_{R,\mathrm{filt}}(M,\Chom_{\rm filt}(N,W)).
\end{equation}
\end{proposition}
\begin{proof}
In the coefficient of $\lambda^m$ only modes through $m$ can occur in
either term of \eqref{eq:hom-action}. The coefficient is polynomial
in $\gamma$ at each $v$. Replacing $v$ by $\partial v$ multiplies
both terms by $\partial+\gamma$. Replacing $a$ by $\partial a$
multiplies them by $-\lambda$ and replacing $f$ by $\partial f$
multiplies them by $\lambda-\gamma$. For two acting elements $a,b$
with parameters $\lambda,\mu$, the mixed terms of the commutator
cancel. The result is the commutator on $W$ evaluated on
$f_{\gamma-\lambda-\mu}(v)$ minus $f_{\gamma-\lambda-\mu}$ evaluated
on the commutator on $N$. This is Jacobi. For $a\in F_sR$ and $f$
of level $i$, each term of bidegree $(m,n)$ in $(\lambda,\gamma)$
on $F_jN$ involves an action mode and a coefficient of $f$ whose
orders sum to $m+n$. Its level is at most $s+i+j-m-n-2$. This gives
\eqref{eq:levels}, including stability of the union. Finally
$u\mapsto(v\mapsto I_\gamma(u,v))$ is $H$-linear by the first
translation rule and takes values in conformal maps by the second.
Equation~\eqref{eq:intertwining} with $\gamma$ replaced by
$\gamma-\lambda$ gives equivariance. Level preservation is
\eqref{eq:bound}. Evaluation reverses these steps, proving the claim.
\end{proof}

Our notation for the total and filtered conformal duals is
\begin{equation}\label{eq:dual}
 M^{*c}=\Chom(M,\C),\qquad M_s^*=\Chom_{\rm filt}(M,\mathbf1_s).
\end{equation}
Values in $\C\mathbf1$ are read as scalars. In particular,
\[
 f_\mu(\partial u)=\mu f_\mu(u),\qquad
 f\in F_i M_s^*\ \Longleftrightarrow\
 \deg_\mu f_\mu(u)\le i+j-s-1\quad(u\in F_jM,\ j\in\Z).
\]
The contragredient formula is
$(a_\lambda f)_\mu(u)=-f_{\mu-\lambda}(a_\lambda u)$.
A bound for each fixed $u$ need not give a bound on the order of the
action on $f$ as a vector in a Hom space. We return to this distinction
in Section~\ref{sec:dual}.

\section{Saturation and generation at the anchor}\label{sec:saturation}

The bound on an intertwining operator can force a stronger bound than
the input filtration suggests. For instance, if $\partial m$ lies in
$F_{i+1}M$, the first translation identity gives the bound for $m$ in
level $i$, even when $m\notin F_iM$. We first extend this observation
to arbitrary polynomial multiples in either input.

\subsection{Division of filtration bounds}

\begin{lemma}\label{s:division}
Let $W$ be a filtered $H$-module and $Y(t)=\sum_{n\ge0}t^n y_n\in W[t]$.
Here $[t^\ell]$ extracts the ordinary monomial coefficient.
Let $P$ be a nonzero scalar polynomial of degree $k$, and take
$A(t)=P(-t)$ or $P(\partial+t)$. For $b\in\Z$ one has
\[
 [t^\ell]A(t)Y(t)\in F_{b+k-\ell}W\quad(\ell\ge0)
 \quad\Longrightarrow\quad
 y_n\in F_{b-n}W\quad(n\ge0).
\]
\end{lemma}
\begin{proof}
Write $A(t)=\sum_{j=0}^k t^{k-j}A_j(\partial)$, where $A_0$ is a
nonzero scalar and $\deg A_j\le j$. The coefficient at $t^{n+k}$ is
$A_0 y_n+\sum_{j=1}^k A_j(\partial)y_{n+j}$. In descending order of
$n$, starting above the degree of $Y$, the sum lies in $F_{b-n}W$
by the bounds already obtained and translation compatibility. Dividing
by $A_0$ proves the assertion even if $W$ has torsion.
\end{proof}

For $M\in\mathcal C_p$ let $SM$ have the same underlying module and
levels $F'_iM$ defined by
\begin{equation}\label{s:filtration}
 F'_iM=
 \begin{cases}
  0,&i<p,\\
  \{m\in M\mid P(\partial)m\in F_{i+\deg P}M
           \text{ for some }0\ne P\in\C[z]\},&i\ge p .
 \end{cases}
\end{equation}
We call this filtration the \emph{saturation at $p$}. The cutoff in
\eqref{s:filtration} retains the specified anchor.

\begin{theorem}[Saturation]\label{t:sat}
The assignment $M\mapsto SM$ is an idempotent endofunctor of
$\mathcal C_p$ and the underlying identity $j_M\colon M\to SM$ is a
natural filtered map. For every filtered $N$, every $h\in\Z$ and
every $W\in\mathcal C_h$, it induces filtered isomorphisms
\begin{align*}
 T_h(M,N)&\ \xrightarrow{\ \sim\ }\ T_h(SM,N),&
 T_h(N,M)&\ \xrightarrow{\ \sim\ }\ T_h(N,SM),\\
 \Chom_{\mathrm{filt}}(SM,W)&\ \xrightarrow{\ \sim\ }\
                  \Chom_{\mathrm{filt}}(M,W),&
 (SM)_h^*&\ \xrightarrow{\ \sim\ }\ M_h^* .
\end{align*}
In particular, saturation preserves the universal polynomials on
the same input vectors. It commutes with normalization of anchors.
\end{theorem}
\begin{proof}
The polynomial $1$ gives $F_iM\subseteq F'_iM$, hence exhaustiveness.
If two vectors have witnesses $P,Q$ in level $i$, the polynomial $PQ$
works for each vector and every linear combination, since multiplication
by $Q(\partial)$ increases the level by at most $\deg Q$, and likewise
for $P$. The levels increase with $i$. The same witness works for
$\partial m$ one level higher. A witness remains valid after applying
a filtered homomorphism. Two successive witnesses multiply to a single
witness in the original filtration, which gives idempotence. Shifting
both $i$ and $p$ by the same integer shifts precisely the levels in
\eqref{s:filtration}.

For $m\in F'_iM$ with witness $P$ and $a\in F_dR$, apply
Lemma~\ref{s:division} to
\[
 a_\lambda(P(\partial)m)=P(\partial+\lambda)a_\lambda m,
 \qquad b=d+i-1.
\]
The action on $M$ is polynomial because $M\in\mathcal C_p$. We obtain
$a_{(n)}m\in F_{d+i-n-1}M$ in the \emph{original} filtration, including
vanishing below $p$. Thus $SM$ belongs to $\mathcal C_p$.

For an intertwining operator into $W$ and $v\in F_jN$, the identities
in the two possible positions of $m$ are
\[
 I_\gamma(P(\partial)m,v)=P(-\gamma)I_\gamma(m,v),\qquad
 J_\gamma(v,P(\partial)m)=P(\partial+\gamma)J_\gamma(v,m).
\]
Both rightmost operator values are polynomials. Lemma~\ref{s:division}
with $b=i+j-1$ gives the bounds for the enlarged levels. Restriction
along $j_M$ therefore identifies the two spaces of operators in each
position. Applying Proposition~\ref{p:binary} to the universal operators
in both directions gives inverse filtered maps, since their composites
fix every coefficient.

For $f\in F_j\Chom_{\mathrm{filt}}(M,W)$ the identity
$f_\gamma(P(\partial)m)=P(\partial+\gamma)f_\gamma(m)$ gives the
same division with $b=i+j-1$. The levels thus coincide, and
precomposition respects the action and translation. Taking
$W=\mathbf1_h$ gives the dual assertion.
\end{proof}

Call $Y\in\mathcal C_p$ \emph{saturated} if $SY=Y$. For such $Y$
the map
\begin{equation}\label{s:reflection}
 \Hom_{\mathcal C_p}(SM,Y)\longrightarrow\Hom_{\mathcal C_p}(M,Y),
 \qquad f\longmapsto f j_M,
\end{equation}
is bijective. Indeed, applying $S$ gives an extension with the same
underlying map, which is necessarily unique.

\subsection{The filtration of the product}

Consider the condition
\begin{equation*}\tag{S}\label{eq:S}
                       SM=H F'_pM .
\end{equation*}
Write $\mathcal S$ for the full subcategory of $\mathcal C_1$ defined
by \eqref{eq:S}. We use the condition at any anchor before normalization.

\begin{proposition}\label{s:strict}
Condition~\eqref{eq:D} implies \eqref{eq:S}. Both inclusions
$\mathcal D\subseteq\mathcal S\subseteq\mathcal C_1$ can be strict.
\end{proposition}
\begin{proof}
Given $m\in M$ under \eqref{eq:D}, write
$P(\partial)m=\sum_j P_j(\partial)u_j$ with $P\ne0$ and $u_j\in F_pM$.
Divide $P_j=P Q_j+S_j$ with $\deg S_j<\deg P$. Then
\[
 P(\partial)\left(m-\sum_j Q_j(\partial)u_j\right)
          =\sum_j S_j(\partial)u_j\in F_{p+\deg P}M.
\]
The vector in parentheses belongs to $F'_pM$, and so do the $u_j$.
This proves \eqref{eq:S}.

Take $R=0$ and $M=He\oplus Hu$ with anchor one, $F_1M=\C e$, and
$F_iM=\sum_{j=0}^{i-1}\partial^j(\C e+\C u)$ for $i\ge2$.
The translation bound holds and $\partial u\in F_2M$ puts $u$ in
$F'_1M$. Yet $M/HF_1M\simeq Hu$. For the other inclusion, a free
module with one basis vector of degree two at anchor one stays
unchanged by saturation and fails \eqref{eq:S}. In fact any basis
filtration is saturated, since multiplying a nonzero vector by
$P(\partial)$ raises its least filtration index by exactly $\deg P$,
as seen in its polynomial coordinates.
\end{proof}

The next theorem extends the generation formula of \cite[\S5]{II}.
The freedom to choose the spanning sets recovers that formula with
the original anchor levels under \eqref{eq:D}.

\begin{theorem}[Generation at the anchor]\label{t:gen}
Suppose $M\in\mathcal C_p$ and $N\in\mathcal C_q$ satisfy
\eqref{eq:S}. Put $s=p+q-1$, $T=T_s(M,N)$. Choose subsets
$U\subseteq F'_pM$ and $V\subseteq F'_qN$ whose images span the
respective localizations over $\C(\partial)$. Set
\[
 B=\spanC\{u\boxtimes^s_{(0)} v\mid u\in U,\ v\in V\}.
\]
Then the original quotient filtration satisfies
\begin{equation}\label{s:levels}
 F_{s+k}T=\sum_{j=0}^k\partial^j B\quad(k\ge0),\qquad T=HB .
\end{equation}
In particular $T$ satisfies \eqref{eq:D}. If the input ranks are
finite, then $T$ is finite and
\[
 \dim_\C F_{s+k}T\le (k+1)\rank M\,\rank N .
\]
\end{theorem}
\begin{proof}
By Theorem~\ref{t:sat} we may compute the product on $SM,SN$.
Write $I_\gamma$ for the universal polynomial. Its value on
$u\in F'_pM$, $v\in F'_qN$ is constant by the bound. Denote it by
$c(u,v)$. First we show that all these constants lie in $B$.
Clearing denominators and killing the possible torsion difference
gives $P(\partial)u=\sum_i P_i(\partial)u_i$ with $u_i\in U$ and
$P\ne0$. Hence
\[
 P(-\gamma)c(u,v)=\sum_i P_i(-\gamma)c(u_i,v).
\]
The coefficient of $\gamma^{\deg P}$ expresses $c(u,v)$ as a linear
combination of $c(u_i,v)$. In the transposed product the same argument
expresses $c^\tau(v,u_i)$ using $c^\tau(v_j,u_i)$ for $v_j\in V$.
Transposition exchanges the arguments of a constant without adding
derivatives, so $c(u,v)\in B$.

Take $m\in F'_{p+a}M$ and $n\in F'_{q+b}N$ with $a,b\ge0$. By
\eqref{eq:S} there are finite expressions
$m=\sum_r\partial^r u_r$ and $n=\sum_j\partial^j v_j$ with $u_r,v_j$
in the saturated anchor levels. The exponents need not be bounded by
$a,b$. But for any $v\in F'_qN$ the polynomial
\[
 I_\gamma(m,v)=\sum_r(-\gamma)^r c(u_r,v)
\]
has degree at most $a$, so $c(u_r,v)=0$ for $r>a$. For any
$u\in F'_pM$ the polynomial
$I_\gamma(u,n)=\sum_j(\partial+\gamma)^j c(u,v_j)$ has degree at
most $b$. Its highest nonzero summand in $j$ contributes its own
leading coefficient $c(u,v_j)$, so $c(u,v_j)=0$ for $j>b$.
Thus
\[
 I_\gamma(m,n)=
 \sum_{r=0}^a\sum_{j=0}^b(-\gamma)^r(\partial+\gamma)^j c(u_r,v_j).
\]
Each term of order $t$ uses at most $a+b-t$ output derivatives.
By Proposition~\ref{p:binary} the coefficients with $a+b-t\le k$
span $F_{s+k}T$. This proves one inclusion in \eqref{s:levels}.
The other follows from $B\subseteq F_sT$ and translation compatibility.
Exhaustiveness gives $T=HB$. Choosing localization bases for $U,V$
proves the dimension bound and finiteness, also for rank zero.
\end{proof}

In particular $\mathcal S$ and $\mathcal D$ are closed under the
anchored product. Section~\ref{sec:operations} treats higher operations
and proves the comparison and coherence results on these classes.

\subsection{Refiltering Virasoro extensions}

Saturating either input keeps the product fixed. Other changes of compatible
filtration can change even its rank. For three families of Virasoro
extensions we determine whether there exists a compatible filtration
satisfying \eqref{eq:D}. Since saturation is itself compatible, existence
of a filtration satisfying \eqref{eq:S} is equivalent to existence
of one satisfying \eqref{eq:D}.

Use $\Vir=HL$, $[L_\lambda L]=(\partial+2\lambda)L$, $\deg L=2$.
Following \cite[\S\S11--13]{I}, let $z=\partial+\alpha$ and
take a free basis $x_0,x_1$ with
\begin{equation}\label{s:action}
 L_\lambda x_0=(z+\delta\lambda)x_0,\qquad
 L_\lambda x_1=(z+\Delta\lambda)x_1+g(z,\lambda)x_0 .
\end{equation}
We use the following representatives of the extensions of
Cheng, Kac and Wakimoto \cite[Theorems~3.1 and~3.2]{CKW}, with
complex parameters and $(r,s,w)\ne(0,0,0)$ in type \textup{(ii)}.
\begin{equation}\label{s:types}
 \begin{array}{ccc}
 \text{Type}&(\delta,\Delta)&g(z,\lambda)\\ \hline
 \text{(ii)} &(0,1)&rz\lambda+s\lambda^2+wz\\
 \text{(iii)}&(\delta,\delta+2)&\lambda^2(2z+\lambda)\\
 \text{(iv)} &(\delta,\delta+3)&z\lambda^2(z+\lambda)
 \end{array}
\end{equation}
To check Jacobi, the diagonal terms for a weight $d$ give
\[
 (z+\lambda+d\mu)(z+d\lambda)-(z+\mu+d\lambda)(z+d\mu)
       =(\lambda-\mu)(z+d(\lambda+\mu)).
\]
For the off-diagonal entry put
\[
 A_g(\lambda,\mu)=(z+\lambda+\Delta\mu)g(z,\lambda)
                       +(z+\delta\lambda)g(z+\lambda,\mu).
\]
Expanding $A_g(\lambda,\mu)-A_g(\mu,\lambda)
-(\lambda-\mu)g(z,\lambda+\mu)$ gives zero on each of
$z,z\lambda,\lambda^2$ in type \textup{(ii)} and on each of
$z\lambda^2,\lambda^3$ in type \textup{(iii)}. In type \textup{(iv)}
its values on $z^2\lambda^2,z\lambda^3$ are respectively
$\delta(\lambda-\mu)\lambda^2\mu^2$ and its negative. This proves
Jacobi in all three cases.

\begin{proposition}\label{s:refiltration}
At any prescribed anchor $p$, type \textup{(ii)} admits a compatible
filtration satisfying \eqref{eq:D} exactly when $s=0$. Neither
type \textup{(iii)} nor type \textup{(iv)} admits one, for any weight.
\end{proposition}
\begin{proof}
For $m=P(z)x_0+Q(z)x_1\in F_pM$, compatibility forces
$\deg_\lambda L_\lambda m\le1$. Condition~\eqref{eq:D} requires
some such $m$ with $Q\ne0$. Its $x_1$-coefficient
$Q(z+\lambda)(z+\Delta\lambda)$ forces $Q$ to be constant if
$\Delta\ne0$, and of degree at most one if $\Delta=0$. Its
$x_0$-coefficient is
\begin{equation}\label{s:coefficient}
 P(z+\lambda)(z+\delta\lambda)+Q(z+\lambda)g(z,\lambda).
\end{equation}
In type \textup{(ii)}, setting $z=0$ gives $Qs\lambda^2$, forcing
$s=0$. Conversely, for $s=0$ assign degrees $p,p,p+1$ to the
generators $zx_0,x_1,x_0$, respectively. Their actions are
\[
 (z+\lambda)zx_0,\qquad
 (z+\lambda)x_1+(r\lambda+w)zx_0,\qquad zx_0 .
\]
These satisfy the mode bounds. On a derivative of order $j$ the
factor $(\partial+\lambda)^j$ adds $j-\ell$ output derivatives at
additional order $\ell$, and differentiating $L$ contributes a factor
$-\lambda$. Thus the degree filtration is compatible. The quotient by
$HF_pM$ is killed by $z$.

For the remaining types write $k=\Delta-\delta\in\{2,3\}$,
$P(z)=\sum_i p_i z^i$, $Q(z)=q_0+q_1z$. For $j=0,1$ the homogeneous
part of \eqref{s:coefficient} of degree $k+1+j$ is
\[
 p_{k+j}(z+\lambda)^{k+j}(z+\delta\lambda)
       +q_j(z+\lambda)^j g(z,\lambda).
\]
Its coefficients at $\lambda^2$ and $\lambda^3$ must vanish.
Setting $z=1$ gives the following matrices on $(p_{k+j},q_j)^t$,
where the matrices for $j=1$ are needed only when $\delta=-k$.
\[
 \begin{array}{c@{\qquad}c@{\qquad}c}
 k & j=0 & j=1,\ \Delta=0\\[2pt]\hline
 2 & \begin{pmatrix}1+2\delta&2\\\delta&1\end{pmatrix}
   & \begin{pmatrix}-3&2\\-5&3\end{pmatrix}\\[7pt]
 3 & \begin{pmatrix}3+3\delta&1\\1+3\delta&1\end{pmatrix}
   & \begin{pmatrix}-6&1\\-14&2\end{pmatrix}
 \end{array}
\]
Both determinants in row $k$ equal $k-1$. Consequently $q_0=0$,
and $q_1=0$ also in the exceptional case $\Delta=0$. This contradicts
the required choice of $m$.
\end{proof}

\begin{example}[A change of rank]\label{s:rank}
Take type \textup{(ii)} with $r=1$, $s=w=\alpha=0$, and let
$N=Hy$ with $L_\lambda y=(\partial+\lambda)y$, $\deg y=1$.
Use anchor one for both inputs. We compare the product ranks for the
two filtrations of \cite[Example~5.4]{II}, shifted from anchor zero
to anchor one. The basis filtration of degrees
$1,2$ on $x_0,x_1$ satisfies the bounds in \eqref{s:action} and is
saturated. By the bound and the translation identities, the three
coefficients in the universal polynomials below generate $M\boxtimes N$
over $H$.
\[
 I_\gamma(x_0,y)=a,\qquad I_\gamma(x_1,y)=b+\gamma c .
\]
They are independent. Indeed, take $a,b,c$ free of degrees $1,2,1$
and give them the actions
\[
 L_\lambda a=\partial a,\quad
 L_\lambda b=(\partial+\lambda)b-\lambda^2a,\quad
 L_\lambda c=\partial c-\lambda a .
\]
The first two form another instance of type \textup{(ii)}. On $a,c$
the matrix is $\partial+\lambda D$ with $Da=0$, $Dc=-a$, so the
diagonal polynomial identity above applies with $d=D$. The bounds
hold on all three generators. The right side of the intertwining
identity on $x_0,y$ gives $\partial a$, and on $x_1,y$ gives
\[
 -\gamma(b+(\gamma+\lambda)c)-\lambda(\gamma+\lambda)a
       +(\partial+\gamma+\lambda)(b+\gamma c)
   = L_\lambda b+\gamma L_\lambda c .
\]
Extending by the two translation identities preserves these equalities
and the bounds, since each extra input derivative contributes one
factor $-\gamma$ or $\partial+\gamma$. This realizes the three
coefficients independently and gives rank three.

In the filtration constructed in Proposition~\ref{s:refiltration},
$\partial x_0$ and $x_1$ have degree one. Thus
$-\gamma I_\gamma(x_0,y)$ must be constant and hence zero.
Only the constant $I_\gamma(x_1,y)$ remains. It can take the value
$y$ in $N$, since the term in $x_0$ disappears and
$-\gamma+(\partial+\gamma+\lambda)=\partial+\lambda$.
The assignment vanishes on $x_0$ and all its derivatives, so it also
respects the new bounds. The product now has rank one.
\end{example}

\section{Higher operations and coherent quotient maps}\label{sec:operations}

Work with normalized anchors. The total degree of a coefficient and
the translation attached to a block of inputs determine the relevant
substitutions. We first give the comparison maps without any assumption
of associativity.

\subsection{Representing one operation}

For a list $M_1,\ldots,M_n$ of filtered modules, $n\ge1$, use
independent parameters $\mathbf t=(t_1,\ldots,t_{n-1})$ and set
$t_n=-\partial-\sum_{i<n}t_i$ on the output. Write $\mathbf u=(u_1,\ldots,u_n)$
and $\mathbf u[i:w]$ for replacement of its $i$th entry by $w$.
Write $e_i$ for the $i$th coordinate vector if $i<n$, and put $e_n=0$.
An $n$-ary operation with target $W$ is a multilinear series
$J_{\mathbf t}(\mathbf u)\in W[[\mathbf t]]$ with
\begin{align}
 J_{\mathbf t}(\mathbf u[i:\partial u_i])&=-t_iJ_{\mathbf t}(\mathbf u),
                                                     \label{o:trans}\\
 a_\lambda J_{\mathbf t}(\mathbf u)
       &=\sum_{i=1}^n J_{\mathbf t+\lambda e_i}(\mathbf u[i:a_\lambda u_i]),
                                                     \label{o:action}\\
 J_{(\alpha)}(F_{d_1}M_1,\ldots,F_{d_n}M_n)
       &\subseteq F_{\sum d_i-|\alpha|-n+1}W.        \label{o:bound}
\end{align}
Here $J_{(\alpha)}$ is the coefficient of
$\mathbf t^\alpha/\alpha!$ for a multi-index $\alpha\in\mathbb N^{n-1}$
with $\mathbb N=\{0,1,\ldots\}$. For $n=1$ these are filtered maps.
For $W\in\mathcal C_1$ all values are polynomials.

Let $\mathcal U_n(M_1,\ldots,M_n)$ have multilinear coefficient
symbols for this series with diagonal translation, modulo the
coefficients of \eqref{o:trans} for $i<n$. Endow it with
\eqref{o:action} and the span filtration assigned by \eqref{o:bound}.
Then put
\[
 \mathcal K^{(n)}=\langle F_0\mathcal U_n\rangle_R,\qquad
 \mathcal V_n(M_1,\ldots,M_n)=\mathcal U_n/\mathcal K^{(n)} .
\]
In particular $\mathcal U_2=\mathcal F_1$, $\mathcal V_2=T_1$,
and $\mathcal V_1$ is the identity on $\mathcal C_1$.

\begin{lemma}\label{o:representation}
The two modules represent operations in filtered modules and in
$\mathcal C_1$, respectively. For $n\ge2$ the latter representation
on normalized inputs is invariant under saturation of any inputs.
Permutations of the inputs act naturally on the latter presentations
by relabelling the $n$ parameters subject to $\sum_i t_i=-\partial$.
\end{lemma}
\begin{proof}
On the symbols before taking relations, \eqref{o:action} commutes
with diagonal translation up to the term $\lambda$ times the action.
For two acting elements, shifts on different slots commute and cancel
in the commutator, while two shifts on one slot add. Jacobi on that
slot gives the action of the bracket. Applying $a_\lambda$ to the
$i$th translation relation gives the sum of shifted relations, since
the extra $\lambda$ occurs precisely in slot $i$. Diagonal translation
gives the last relation. For mode $m$ in \eqref{o:action}, a mode $j$
on an input with $i<n$ increases the required coefficient order by
$m-j$, and for $i=n$ one has $j=m$. The change of filtration index
is therefore at most $s-m-1$ for $a\in F_sR$. Translation increases
it by at most one. Sending each generator to the corresponding
coefficient of an operation proves representability. Into $\mathcal C_1$
this assignment kills $F_0$ and hence $\mathcal K^{(n)}$.

For a polynomial one may change which slot is dependent. In such a
change each occurrence of $\partial$ replaces one parameter degree
and raises the level by at most one. Formula~\eqref{o:action} is
invariant because applying $a_\lambda$ changes the output $\partial$
to $\partial+\lambda$ before adding $\lambda$ to the parameter of
the acted-on slot. More explicitly, if the new dependent slot is $j$, the parameter
fed into the old independent slot $\ell$ in the $i$th summand is
$t_\ell-\lambda\delta_{\ell j}+\lambda\delta_{\ell i}$.
This is exactly the rule of first shifting the independent
parameters in the new coordinates and then eliminating slot $j$.
Translation is already symmetric in \eqref{o:trans}.
The permutation laws follow by substitution on polynomials. Finally,
for $n\ge2$ make the slot being saturated independent. With the other
exponents fixed, a witness $P$ in \eqref{s:filtration} multiplies
the value by $P(-t_i)$. Lemma~\ref{s:division} yields precisely
\eqref{o:bound} with the enlarged level. This identifies the two
universal polynomials in both directions.
\end{proof}

\subsection{Partitions and refinement}

We extend the comparison for binary trees in
\cite[Proposition~6.7 and Theorem~6.8]{II} to partitions and their
refinements, replacing \eqref{eq:D} by the weaker condition \eqref{eq:S}.

Partition the inputs into consecutive nonempty blocks $B_1,\ldots,B_k$.
Write $M_B$ for the input list in $B$ and $\mathcal V_B$ for
$\mathcal V_{|B|}(M_B)$, with the same convention for $\mathcal U_B$.
Use parameter $T_j=\sum_{i\in B_j}t_i$ on block $j$. Within each
block use its leaf parameters except the last.

\begin{theorem}[Substitution]\label{t:coherence}
For $M_i\in\mathcal C_1$ there are natural strict surjections
\begin{equation}\label{o:partition}
 \pi_{B_1,\ldots,B_k}\colon
 \mathcal V_n(M_1,\ldots,M_n)\longrightarrow
                     \mathcal V_k(\mathcal V_{B_1},\ldots,\mathcal V_{B_k})
\end{equation}
sending the universal operation to the indicated composite.
They commute with refinement and with permutations of blocks and of
their entries. A sufficient condition for \eqref{o:partition} to be
an isomorphism is that, for each block of size at least two, every
input outside that block belong to $\mathcal S$.

In particular all comparisons between trees on $\mathcal S$ are
isomorphisms. The product makes $\mathcal S$ and $\mathcal D$
symmetric semimonoidal categories, with the symmetry \eqref{eq:tau}.
\end{theorem}
\begin{proof}
First keep all preliminary modules. The $T_j$ for $j<k$ and the
independent variables inside the blocks form another system of
$n-1$ variables. Its inverse recovers the last variable of each
nonfinal block by subtraction. The transformation is homogeneous
and invertible, so also defined on formal series. One has a filtered
isomorphism
\begin{equation}\label{o:preliminary}
 \mathcal U_n(M_1,\ldots,M_n)
    \simeq\mathcal U_k(\mathcal U_{B_1},\ldots,\mathcal U_{B_k}).
\end{equation}
Indeed, composition gives \eqref{o:trans} because the translation on
a block is the sum of its input translations, acting as $-T_j$ in
the outer operation. Acting on one input shifts its block parameter
and its own independent parameter whenever these are present.
This gives \eqref{o:action}. The level losses add since
$(k-1)+\sum_j(|B_j|-1)=n-1$. Conversely, rewrite the universal
$n$-ary series in these variables and extract all inner coefficients,
leaving a series in the $T_j$, $j<k$. The resulting multilinear rule
on inner symbols respects every inner relation by \eqref{o:trans}.
The sum of the translation laws in each block gives the outer
translation law. Grouping \eqref{o:action} by blocks gives outer
equivariance with exactly the inner action on their symbols.
The inverse change preserves total degree, hence the bound. The
maps are inverse by coefficient extraction.

Pass now to the inner quotients and the outer quotient. All their
levels lift, so the coefficient spans give a levelwise surjection
from \eqref{o:preliminary}. Its target kills $F_0$, giving
\eqref{o:partition}. At each vertex of a refined tree the variable
is the sum of the parameters of its leaves. This formula is
independent of the order of refinement. For a dependent variable at
an inner vertex, its output translation acts as minus the sum for
that vertex in the next operation. This proves the same formula
under permutations by Lemma~\ref{o:representation}. Equality on all
coefficients proves the asserted identities of maps.

It remains to prove invertibility. The case $k=1$ is immediate.
For $k\ge2$ we may saturate all the inputs by
Lemma~\ref{o:representation}, using the outer operation for any
singleton block. Consider the inverse description in
\eqref{o:preliminary} with target $\mathcal V_n$. Group just one
nonsingleton block $B$, leaving all exterior leaves separate.
If the entry of $\mathcal U_B$ lies in $F_0$ and the exterior
vectors in level one, \eqref{o:bound} puts every coefficient in
level at most zero. The exterior modules are generated at level one
after saturation. Thus \eqref{o:trans} gives vanishing for arbitrary
exterior vectors.

The common nullspace in the block slot is an $R$-submodule. It is
stable under translation by \eqref{o:trans}. In \eqref{o:action}
all terms except the one for this slot vanish when its entry belongs
to the nullspace. Undoing the shift of the corresponding parameter
leaves zero for every mode on the entry. Consequently the nullspace
contains $\langle F_0\mathcal U_B\rangle_R$. Regrouping the other
blocks just extracts coefficients after another invertible linear
change in the exterior variables and block sums. Hence each inner
kernel is killed with all other entries arbitrary. The rule factors
through all inner quotients, still with the bound by levelwise
lifting, and then through the outer quotient. This gives the inverse
of \eqref{o:partition} on the generating coefficients.

Theorem~\ref{t:gen} supplies closure under the product. Applying
\eqref{o:partition} recursively identifies each tree on $\mathcal S$
with the same $\mathcal V_n$. The identifications respect every
subtree substitution by refinement. Therefore both paths of the
pentagon and of each symmetry hexagon agree on all coefficients.
This gives the stated associativity and symmetry without a unit.
\end{proof}

\subsection{Full kernels and the direction of comparison}

For three objects $M,N,P$ let $W_L=(M\boxtimes N)\boxtimes P$ and
$W_R=M\boxtimes(N\boxtimes P)$. Write $\pi_L,\pi_R$ for the maps
in \eqref{o:partition} with source $\mathcal V_3$. Let $A$ denote
the change between the two preliminary iterates in
\eqref{o:preliminary}. In the notation of \cite[\S3]{II}, it takes
the left series with inner parameter $\gamma$ and outer parameter
$\eta$ to the right series with parameters $\gamma$ outside and
$\eta-\gamma$ inside. Write $\mathcal D_L,\mathcal D_R$ for the
\emph{full} kernels of the preliminary projections to $W_L,W_R$,
including the relations from the outer bound.

\begin{corollary}\label{o:full}
A canonical comparison $W_L\to W_R$ exists if and only if
$A(\mathcal D_L)\subseteq\mathcal D_R$, and is then a strict
surjection. It is an isomorphism if and only if
\begin{equation}\label{o:criterion}
                      A(\mathcal D_L)=\mathcal D_R .
\end{equation}
The forward comparison exists if $P\in\mathcal S$, and the reverse
one exists if $M\in\mathcal S$. On any collection of triples closed
under reversal, existence in the forward direction on every triple
implies invertibility on every triple.
\end{corollary}
\begin{proof}
The comparison must carry the class of $z$ to that of $Az$.
This is well defined precisely under the inclusion, has kernel
$A^{-1}(\mathcal D_R)/\mathcal D_L$, and is a strict surjection
since $A$ is a filtered isomorphism and both filtrations are
quotient filtrations. Theorem~\ref{t:coherence} makes $\pi_L$
invertible under the condition on $P$, giving $\pi_R\pi_L^{-1}$.
It makes $\pi_R$ invertible under the condition on $M$.
Finally, reversing the three leaves interchanges the two trees
by the inner and outer transpositions. By permutation compatibility
the forward map for the reversed triple then induces a map sending
$\pi_R$ to $\pi_L$. Its two composites with the forward map fix
the images of $\pi_L$ and $\pi_R$, respectively.
\end{proof}

More generally, a comparison along any edge of a tree that is defined
on a subtree sends the projection for the first tree to that for the
second, by functoriality and refinement. Thus all parallel paths of
defined comparisons inducing the same permutation of leaves agree, even when some edges have no inverse.
Corollary~\ref{o:full} concerns the specified coefficient rule. It
does not classify other possible natural transformations between
the underlying functors.

\subsection{Two obstructions for the general conformal algebra}\label{ex:gc}

Let $R=gc_1=H[x]$, in the convention
\[
 A\circ_\lambda B=A(-\lambda,x+\lambda+\partial)B(\lambda+\partial,x),
 \qquad [A_\lambda B]=A\circ_\lambda B-B\circ_{-\lambda-\partial}A .
\]
Give $x^r$ basis degree $r+1$. Use the adjoint action on $R$.
For $\alpha\in\C$ let $V_\alpha=Hv_\alpha$ with
$A_\lambda v_\alpha=A(-\lambda,\lambda+\partial+\alpha)v_\alpha$,
and abbreviate $V=V_0$, $v=v_0$, of basis degree one.
The two products $(A\circ_\lambda B)\circ_{\lambda+\mu} C$ and
$A\circ_\lambda(B\circ_\mu C)$ both equal
\[
 A(-\lambda,x+\lambda+\partial)
 B(-\mu,x+\lambda+\mu+\partial) C(\lambda+\mu+\partial,x).
\]
The two translation laws follow by inserting $\partial A,\partial B$.
In particular
\begin{equation}\label{o:derivation}
 [D_\lambda(A\circ_\gamma B)]
   =[D_\lambda A]\circ_{\lambda+\gamma}B
                    +A\circ_\gamma[D_\lambda B].
\end{equation}
Indeed, in the expansion on the right the two middle terms
$-(A\circ_{-\lambda-\partial}D)\circ_{\lambda+\gamma}B$
and $A\circ_\gamma(D\circ_\lambda B)$ cancel by associativity,
since $-\lambda-\partial$ becomes $\gamma$ in the first slot
at parameter $\lambda+\gamma$.
The remaining terms are $D\circ_\lambda(A\circ_\gamma B)$ and
$-(A\circ_\gamma B)\circ_{-\lambda-\partial}D$.
Subtracting the transposed identity gives Jacobi.
On $v_\alpha$, the product of
$A(-\lambda,\lambda+\partial+\alpha)$ and
$B(-\mu,\lambda+\mu+\partial+\alpha)$ computes both
$A_\lambda(B_\mu v_\alpha)$ and
$(A\circ_\lambda B)_{\lambda+\mu}v_\alpha$.
Antisymmetrizing proves the module identity. The degree bounds
follow by counting powers of $x,\partial$ and the parameters.

\begin{proposition}\label{o:gc}
For every compatible choice of filtrations on $V_\alpha,V_\beta$
and every $h$ one has $T_h(V_\alpha,V_\beta)=0$. With the indicated
basis filtrations the other two products are
\[
 R\boxtimes V\simeq V,\qquad R\boxtimes R\simeq R\oplus R .
\]
The first isomorphism is the action. The second, denoted by $\Theta$,
is given by the two orders of composition.
\end{proposition}
\begin{proof}
For a polynomial intertwining operator set
$Y(\gamma)=I_\gamma(v_\alpha,v_\beta)=\sum e_n\gamma^n/n!$ and $e_{-1}=0$.
Application of $x^2_\lambda$ gives
$(\alpha-\gamma)^2Y(\gamma+\lambda)
+(\partial+\lambda+\gamma+\beta)^2Y(\gamma)$.
The coefficient linear in $\lambda$ therefore gives
\[
 x^2_{(1)}e_n=\alpha^2 e_{n+1}+
 (2\partial+2\beta-2\alpha n)e_n+n(n+1)e_{n-1}.
\]
Starting with the zero tail, this makes every $e_n$ zero by descending
induction. The translation laws determine the operator on the whole
pair. This argument needs only polynomial values.

For $R,V$ write $w=I_\gamma(1,v)\in F_1W$, necessarily constant.
For $r\ge1$ equivariance gives
\[
 x^r_\lambda w=\sum_{i=1}^r\binom ri(-\gamma)^i
        I_{\lambda+\gamma}(x^{r-i},v)+(\partial+\lambda+\gamma)^r w .
\]
The linear and constant coefficients in $\gamma$ give, respectively,
$I_\lambda(x^{r-1},v)=(\partial+\lambda)^{r-1}w$ and
$x^r_\lambda w=(\partial+\lambda)^r w$. Also $1_\lambda w=w$.
Thus $v\mapsto w$ gives the unique filtered map from $V$ factoring
$I$ through the action, which is itself an intertwining operator by
the module identity.

For $Q=R\boxtimes R$ the filtered map
\[
 \Theta(A\boxtimes_\gamma B)
       =(A\circ_\gamma B,\ B\circ_{-\gamma-\partial}A)
\]
exists by \eqref{o:derivation} and transposition. Put
$e_n^{pq}=x_n(x^p,x^q)$ in $Q$. Each such symbol has degree
$p+q+1-n$, translation has degree one, and $x^r_{(m)}$ has degree
$r-m$ by the homogeneous bracket formula. Thus the submodule
generated by degrees at most zero is homogeneous and $Q$ is graded
in positive degrees. For $k\ge0$ the elements
\[
 \ell_k=e_0^{0,k}+\frac{e_1^{0,k+1}}{k+1},\qquad
 \rho_k=-\frac{e_1^{0,k+1}}{k+1}
\]
map to $(x^k,0),(0,x^k)$.

We prove generation modulo $\partial$ in each degree $d\ge1$.
In $\overline Q_d=Q_d/\partial Q_{d-1}$, with $Q_d$ the homogeneous
component, put $a_m=[e_m^{0,d+m-1}]$, $b_m=[e_m^{d+m-1,0}]$.
Then
\begin{equation}\label{o:axes}
 b_0=a_0,\qquad
 b_m=(d+m-1)!\left(\frac{a_1}{d!}+\frac{a_0}{(d-1)!}\right)
                        \quad(m\ge1).
\end{equation}
In fact $e_1^{00}=0$. In $x^{d+m}_{(m)}e_1^{00}$ the first slot gives
$-(d+m)b_m$, from the linear term of $(x-\gamma)^{d+m}-x^{d+m}$.
In the second slot the bracket reduces modulo output translations to
$(x+\lambda+\gamma)^{d+m}-x^{d+m}$. Its contribution at
$\lambda^m\gamma/m!$ for $m=0$ is $d a_0$.
For $m\ge1$ choosing $\lambda^m$ or $\lambda^m\gamma$ in the bracket
gives $(d+m)!(a_1/d!+a_0/(d-1)!)$. This proves \eqref{o:axes}.
Transposition exchanges $b_m$ with $(-1)^m a_m$ modulo $\partial$.
By \eqref{o:axes} for $m=0,1$ it preserves the span of $a_0,a_1$,
which therefore contains both families.

Quotient $\overline Q_d$ further by that span. For fixed $q\ge0$
put $c=d-q-1$, $n_0=\max(0,-c)$ and
$W_n=[e_n^{n+c,q}]/(n+c)!$ for $n\ge n_0$. For $k\ge q+1$ we have
$e_k^{0q}=0$. Apply $x^{m+k+c}_{(m)}$ for $m\ge n_0$.
The terms acting on the second slot have first entry $1$ and hence
vanish in this quotient. Those acting on the first give
\[
                  \sum_{i=1}^k(-1)^i\binom ki W_{m+k-i}=0 .
\]
Indeed, writing $r=m+k+c$, the term $(-\gamma)^i$ contributes
$\binom ri k!/(k-i)!$, and normalization contributes $(r-i)!$,
giving $r!\binom ki$. For the forward shift $Z$ on sequences the
equations for consecutive $k,k+1$ read
$(Z-1)^k W=Z^kW$, $(Z-1)^{k+1}W=Z^{k+1}W$.
Subtracting the first multiplied by $Z-1$ gives $Z^kW=0$.
Since the coefficient of $W_m$ is $(-1)^k$, descending induction
gives $W_m=0$ for all $m\ge n_0$. This exhausts all generators
modulo $\partial$. Thus $\ell_{d-1},\rho_{d-1}$ span modulo
$\partial Q_{d-1}$, and induction on $d$ proves $H$-generation.
Their images over all $d$ form a free basis. Hence $\Theta$ is a
graded isomorphism.
\end{proof}

\begin{corollary}\label{o:obstructions}
On $(R,R,V)$ the forward comparison is a proper surjection.
On $(R,R,R)$ the two iterates are isomorphic as filtered modules
but neither canonical comparison exists.
\end{corollary}
\begin{proof}
In the first case the iterates are $V\oplus V$ and $V$ by
additivity, and $V\in\mathcal D$ gives the surjection by
Corollary~\ref{o:full}. In the second case both are $R^{\oplus4}$.
The forward comparison would have to carry
$(1\boxtimes_\gamma 1)\boxtimes_\eta x$ to
$1\boxtimes_\gamma(1\boxtimes_{\eta-\gamma}x)$.
The former is independent of $\gamma$ at fixed $\eta$.
In the latter expression, first projecting by the first component
of $\Theta$ inside gives $x$ there. Projecting by the second
component outside gives $x-\gamma$. Its linear coefficient cannot
come from the source. Reversal excludes the other direction by
Corollary~\ref{o:full}.
\end{proof}

Restriction to the Virasoro subalgebra $Hx$ changes even the first
vanishing result of Proposition~\ref{o:gc}. Indeed
$[x_\lambda x]=(\partial+2\lambda)x$ and
$x_\lambda v=(\partial+\lambda)v$, so the restricted $V$ is
$M_{1,0}$, whose product with itself is $M_{1,0}$ by the computation
in Theorem~\ref{t:weights}.

\section{Right adjoints and the filtered conformal Hom}\label{sec:adjoints}

Currying gives a map to a filtered conformal Hom whose levels can
extend below the source anchor. Two restrictions enter the construction
of an internal Hom. The first enforces the anchor on every translate
and every iterated mode. The second selects the part detected by
sources in $\mathcal D$ or $\mathcal S$.

\subsection{The right adjoint at a fixed anchor}

For a filtered $R$-module $Y$ consider words $D$ in the operators
$\partial$ and $a_{(m)}$, $a\in F_dR$. Assign the letters the shifts
$1$ and $d-m-1$, respectively. We allow every choice of $d$ for
which $a\in F_dR$. Let $c(D)$ be the sum of the shifts, with value
zero on the empty word, which acts by the identity. For $p\in\Z$ set
\begin{equation}\label{a:words}
 \begin{split}
 G_iY&=\{y\in F_iY\mid Dy=0\text{ for every }D
                                      \text{ with }i+c(D)<p\},\\
 \Gamma_pY&=\bigcup_{i\in\Z}G_iY,\qquad F_i\Gamma_pY=G_iY .
 \end{split}
\end{equation}

\begin{theorem}[Anchored adjunction]\label{t:adjoint}
The inclusion of $\mathcal C_p$ into the category of all filtered
$R$-modules has right adjoint $\Gamma_p$. For $N\in\mathcal C_q$,
$X\in\mathcal C_p$ and $W\in\mathcal C_h$, there is a natural
bijection
\begin{equation}\label{a:adjunction}
 \Hom_{\mathcal C_h}(T_h(X,N),W)
   \simeq
 \Hom_{\mathcal C_p}\bigl(X,\Gamma_p\Chom_{\mathrm{filt}}(N,W)\bigr).
\end{equation}
The representing object on the right is saturated at $p$. No relation
among $p,q,h$ is required.
\end{theorem}
\begin{proof}
The spaces $G_iY$ increase with $i$ and are zero for $i<p$ by the
empty word. If a letter $A$ has shift $e$ and $y\in G_iY$, then
$Ay\in F_{i+e}Y$. Whenever $i+e+c(D)<p$, the word $DA$ kills $y$,
so $Ay\in G_{i+e}Y$. The union is therefore an $R$-submodule and
the levels in \eqref{a:words} make it an object of $\mathcal C_p$.
In particular its action is polynomial, even if the action on $Y$
is formal.

For a filtered $R$-map $f\colon X\to Y$ and $x\in F_iX$ one has
$Dx\in F_{i+c(D)}X$. Thus $Df(x)=f(Dx)=0$ if $i+c(D)<p$,
and $f$ factors uniquely through the filtered inclusion
$\Gamma_pY\to Y$. A filtered map between two targets preserves
each of the word conditions. This proves functoriality and the
first adjunction.

Now take $Y=\Chom_{\mathrm{filt}}(N,W)$. By
Propositions~\ref{p:binary} and~\ref{p:hom} a map on the left of
\eqref{a:adjunction}, with corresponding operator $I_\gamma$, gives
the filtered map $X\to Y$ sending $x$ to $v\mapsto I_\gamma(x,v)$.
The factorization just proved gives the right side. Conversely,
evaluation after inclusion in $Y$ recovers the operator. The two
rules commute with maps in all three variables.

Put $Z=\Gamma_pY$. By Theorem~\ref{t:sat} and naturality in $X$,
precomposition by $j_X$ induces a bijection
$\Hom_{\mathcal C_p}(SX,Z)\to\Hom_{\mathcal C_p}(X,Z)$.
For $X=Z$ the identity lifts to a filtered map $SZ\to Z$.
Its underlying map is the identity, so $F'_iZ\subseteq F_iZ$ for
every $i$. The reverse inclusion holds by construction.
\end{proof}

\begin{example}[Why all words occur]\label{a:truncation}
Let $R=Ha$ be abelian with $\deg a=1$. For any $\ell\ge2$ take $W$
free on $u_0,\ldots,u_\ell$ of degrees $1,\ldots,\ell+1$ with
\[
 a_\lambda u_0=0,\qquad a_\lambda u_j=\lambda u_{j-1}
                    \quad(1\le j\le\ell).
\]
The two successive actions on $u_j$ give $\lambda\mu u_{j-2}$ in either
order for $j\ge2$ and vanish for $j<2$. The mode of order one
lowers degree by one, so extension by sesquilinearity respects the
bounds. Let $N=Hv$ be trivial of degree one. In
$Y=\Chom_{\mathrm{filt}}(N,W)$ define $f^j$ by $f^j_\gamma(v)=u_j$,
extended by $f^j_\gamma(P(\partial)v)=P(\partial+\gamma)u_j$.
Its least level is $j+1$, and $a_\lambda f^j=\lambda f^{j-1}$
for $1\le j\le\ell$ by the Hom action.

At $p=2$ deleting the levels below two leaves $f^1$ in level two
but removes its required image in level one. In fact no fixed bound
on word length suffices. For $P(\partial)a\in F_dR$ we have
\[
 (P(\partial)a)_\lambda(Q(\partial)f^j)
   =P(-\lambda)Q(\partial+\lambda)\lambda f^{j-1}\quad(j\ge1).
\]
Since $\deg P\le d-1$, the coefficient of order $m$ has polynomial
degree in $\partial$ at most $\deg Q+d-m$, an increase of at most
the letter's shift plus one. Translation increases degree by one.
Hence a word $D$ with $r<\ell$ modes takes $f^\ell$ to a polynomial
multiple of $f^{\ell-r}$ of degree at most $c(D)+r$. If
$\ell+1+c(D)<2$, then $c(D)\le-\ell$ and $c(D)+r<0$.
All these tests pass,
whereas $a_{(1)}^\ell f^\ell=f^0\ne0$ excludes $f^\ell$ from
$G_{\ell+1}Y$.
\end{example}

\subsection{Restriction to the two semimonoidal categories}

For $Z\in\mathcal C_1$ define
\begin{equation}\label{a:delta}
 \Delta Z=\sum_{\substack{L\subseteq Z\ \text{an }R\text{-submodule}\\
                          L/HF_1L\ \text{torsion}}} L ,
 \qquad F_i L=L\cap F_iZ .
\end{equation}
Give $\Delta Z$ the intersection filtration as well.

\begin{lemma}\label{a:coreflection}
The inclusion $\mathcal D\hookrightarrow\mathcal C_1$ has right
adjoint $\Delta$. If $Z$ is saturated, so is $\Delta Z$.
\end{lemma}
\begin{proof}
Each element of the sum in \eqref{a:delta} is a finite sum of
elements from the indicated submodules. A product of their nonzero
multipliers carries it into $HF_1\Delta Z$, proving \eqref{eq:D}.
For $X\in\mathcal D$ the image of a filtered map $X\to Z$ satisfies
\eqref{eq:D} in the intersection filtration, since its level one
contains the image of $F_1X$. The map therefore factors uniquely
through $\Delta Z$. This also shows that maps of targets restrict
to maps of the indicated sums. Finally, a saturation witness for
an element of $\Delta Z$ is a witness in $Z$. If $Z$ is saturated,
membership in the desired level of $\Delta Z$ follows by intersection.
\end{proof}

\begin{theorem}[Internal Homs]\label{a:restriction}
Let $N\in\mathcal S$, $W\in\mathcal C_1$, and put
$Y=\Chom_{\mathrm{filt}}(N,W)$. Then $Y=\Gamma_1Y$ is saturated.
For every $X\in\mathcal S$ there is a natural bijection
\begin{equation}\label{a:restricted}
 \Hom_{\mathcal C_1}(X\boxtimes N,W)
       \simeq \Hom_{\mathcal C_1}(X,\Delta Y).
\end{equation}
Thus in both $\mathcal D$ and $\mathcal S$ the internal Hom is
$\Delta\Chom_{\mathrm{filt}}(N,W)$ when $N,W$ belong to the
respective category.
\end{theorem}
\begin{proof}
By Theorem~\ref{t:sat} replacing $N$ by $SN$ preserves every
level of $Y$. For $f\in F_0Y$ and $v\in F'_1N$ the coefficient
$f_{(n)}(v)$ lies in $F_{-n}W=0$ for all $n\ge0$. Since
$N=HF'_1N$, the translation identity gives $f=0$. This proves
$Y\in\mathcal C_1$, where \eqref{a:words} leaves all levels
unchanged. Saturation follows from Theorem~\ref{t:adjoint}.

By Lemma~\ref{a:coreflection} the object $\Delta Y$ is also saturated.
For $X\in\mathcal S$ the object $SX$ belongs to $\mathcal D$, so
with morphisms in $\mathcal C_1$ we have
\[
 \Hom(X,Y)\simeq\Hom(SX,Y)
      \simeq\Hom(SX,\Delta Y)\simeq\Hom(X,\Delta Y).
\]
The outer identifications are \eqref{s:reflection}, and the middle
one is the adjunction of Lemma~\ref{a:coreflection}. Combining them
with \eqref{a:adjunction} proves \eqref{a:restricted}. The product
stays in the indicated categories by Theorem~\ref{t:gen}, while
$\Delta Y\in\mathcal D\subseteq\mathcal S$. Both categories are
full. Transposition gives the adjunction for the other variable.
\end{proof}

\subsection{The basis filtration and finiteness of the adjoint}

\begin{theorem}\label{a:finite}
With $N,W,Y$ as in Theorem~\ref{a:restriction}, let $U=F_1\Delta Y$.
Translation induces an isomorphism of filtered $H$-modules
\begin{equation}\label{a:basis}
 H\otimes U\xrightarrow{\ \sim\ }\Delta Y,\qquad
 F_i\Delta Y=\bigoplus_{j=0}^{i-1}\partial^j U\quad(i\ge1).
\end{equation}
Here $U$ is the largest vector subspace of $F_1Y$ whose $H$-span
is stable under all modes. If $N$ has finite rank $m$ and
$d=\dim_\C F_1W$ is finite, then
\[
 \rank\Delta Y=\dim_\C U\le md,\qquad
 \dim_\C F_i\Delta Y\le i m d\quad(i\ge1).
\]
In particular the adjunction restricts in both categories to finite
objects with finite-dimensional levels.
\end{theorem}
\begin{proof}
Choose $B\subseteq F'_1N$ mapping to a basis after localization,
which is possible by \eqref{eq:S}. Let $V=\prod_{v\in B}W$.
The restriction map
\[
 \rho\colon Y\longrightarrow V[\gamma],\qquad
 f\longmapsto\bigl(f_\gamma(v)\bigr)_{v\in B}
\]
is well defined even for infinite $B$. Indeed, by saturation of
the input bounds, for $f\in F_iY$ each coordinate has degree at
most $i-1$, uniformly in $v$. Give $V[\gamma]$ the $H$-action
$\partial=-\gamma$. Then $\rho$ is $H$-linear and injective.
If $f$ vanishes on $B$, for any $v\in N$ take $P\ne0$ with
$P(\partial)v\in HB$ by clearing denominators and annihilating the
torsion difference. Thus $P(\partial_W+\gamma)f_\gamma(v)=0$.
The leading coefficient in $\gamma$ gives $f_\gamma(v)=0$.

The image $U_0=\rho(U)$ consists of constants in $V$. For
$f\in\Delta Y$, condition~\eqref{eq:D} gives $P\ne0$ with
$P(-\gamma)\rho(f)\in U_0[\gamma]$. In $(V/U_0)[\gamma]$
multiplication by $P(-\gamma)$ is injective, so
$\rho(f)\in U_0[\gamma]$. Conversely $\rho(\Delta Y)$ contains
$U_0[\gamma]$ by translation stability. The powers of $\gamma$
are independent on constant vectors. The uniform degree bound and
translation compatibility now give both inclusions in \eqref{a:basis}.
In particular $HU$ is stable under all modes. If $U'\subseteq F_1Y$
has this property, then $HU'$ satisfies \eqref{eq:D} with its
induced filtration, hence $HU'\subseteq\Delta Y$ and $U'\subseteq U$.

For $|B|=m<\infty$ we have $U_0\subseteq\prod_{v\in B}F_1W$,
which gives the dimension assertions. They imply finiteness of the
adjoint without a bound on higher levels of $W$. For the restriction
in the statement, closure under the product follows from
Theorem~\ref{t:gen}.
\end{proof}

The stability requirement on $HU$ can be decisive. For $\Vir$ take
$N=Hv$ trivial and $W=Hw$ with $L_\lambda w=(\partial+\lambda)w$,
both of degree one. Then $F_1Y$ is spanned by the map with
$f_\gamma(v)=w$. Its $H$-span takes values in $\C[\gamma]w$ on $v$,
whereas $(L_{(0)}f)_\gamma(v)=\partial_Ww$. Thus $\Delta Y=0$.

\begin{example}[Sharpness and failure of finite representability]\label{a:failure}
For $R=0$ and $N$ free on $m$ basis vectors of degree one,
every assignment of values in $F_1W$ on that basis extends to a
level-one conformal map by the second translation identity.
There are no mode conditions, so $U=F_1Y\simeq(F_1W)^m$ and
both dimension bounds are attained.

In particular let $N=Hv$ have degree one. If $\dim_\C F_1W$ is
infinite, the functor $X\mapsto\Hom_{\mathcal C_1}(X\boxtimes N,W)$
on the finite objects of $\mathcal D$ or $\mathcal S$ has no
representative there. Indeed, suppose a finite object $Z$ represents it.
Let $E_\gamma$ be the operator on $Z,N$ corresponding to $\id_Z$.
Testing on $X=Hx$ of degree one, every $w\in F_1W$ occurs as the
constant value $I_\gamma(x,v)=w$. Naturality therefore gives
$z\in F_1Z$ with $E_\gamma(z,v)=w$. Choose more linearly independent
$w_i$ than the rank of $Z$ and take corresponding $z_i$. A nontrivial
relation $\sum_i P_i(\partial)z_i=0$ exists by localization, after
killing any torsion remainder. Applying $E_\gamma(-,v)$ gives
$\sum_i P_i(-\gamma)w_i=0$, contradicting independence.

Taking $W=Hw$ with $F_1W=W$ makes both inputs finite and generated
at the anchor. The same argument works in the full subcategory of
all finite objects of $\mathcal C_1$. Thus finite generation alone
does not ensure the existence of a right adjoint there.
\end{example}

\section{Conformal duals, annihilators and evaluation}\label{sec:dual}

Taking a conformal dual of a product introduces a second polynomial
variable. Keeping both variables gives a realization inside the
ordinary tensor product of the two duals in finite rank. Scalar
evaluation uses just the intertwining variable. For maps in the
reverse direction we ask whether they can be chosen dinaturally.

\subsection{Locality and the two biduals}
For a filtered module $U$ recall the full dual $U^{*c}$ and the filtered
dual $U_s^*$. Their elements satisfy $f_\mu(\partial u)=\mu f_\mu(u)$
and their actions are
\[
 (\partial f)_\mu(u)=-\mu f_\mu(u),\qquad
 (a_\lambda f)_\mu(u)=-f_{\mu-\lambda}(a_\lambda u).
\]
In particular,
\begin{equation}\label{d:level}
 f\in F_q U_s^*\quad\Longleftrightarrow\quad
 \deg_\mu f_\mu(u)\le q+i-s-1\quad(u\in F_iU,\ i\in\Z).
\end{equation}
We write $g^*$ for precomposition with a filtered map $g$, using the
dual specified by its domain. For a basis filtration with basis $u_j$
of degrees $d_j$, it suffices to test \eqref{d:level} on $u_j$.
Indeed a derivative of order $k$ multiplies the value by $\mu^k$.
For a finite basis this gives $U_s^*=U^{*c}$ with dual basis $u_j^*$,
defined by $(u_j^*)_\mu(u_k)=\delta_{jk}$, of degrees $s+1-d_j$.

\begin{proposition}\label{d:local}
If $U$ has finite rank, both duals are finite free $H$-modules,
and $U_s^*$ has a basis filtration. If $U$ is also conformal, the
full dual is conformal.
\end{proposition}
\begin{proof}
Choose $u_1,\ldots,u_r$ giving a basis after localization. For any
$u\in U$, clearing denominators and killing the torsion difference
gives $P(\partial)u=\sum_i P_i(\partial)u_i$ with $P\ne0$.
Restriction to these vectors embeds $U^{*c}$ in $\C[\mu]^r$ with
translation $-\mu$. Both duals are therefore finite free over the
principal ideal domain $H$. For conformal $U$ the $r$ values of
$a_\lambda f$ are polynomials in $\lambda$. Their maximum degree
bounds that of every value, since multiplication by $P(\mu)$ does
not change the $\lambda$-degree of a nonzero polynomial.

Put $D=U_s^*$. The same restriction and \eqref{d:level} give finite
levels and a lower bound on their indices for nonzero elements.
Multiplication by $\partial$ raises the least index of each nonzero
element by exactly one, so multiplication by its symbol is injective
on $\gr D$. In each degree choose a complement to the image of the
preceding degree under this multiplication. Induction from the lower
bound decomposes each graded piece as the direct sum of all translates
of these complements in that degree. Lift bases of the complements
to $D$. Subtracting leading terms in descending order now expresses
every element in the prescribed level as a sum of allowed translates
of the lifts. Any nonzero polynomial relation among the lifts would
give a relation among those translates in the highest degree involved.
This proves that the lifts form an $H$-basis, necessarily finite.
\end{proof}

\begin{example}\label{d:local-ex}
The filtered dual can vanish for a free module of rank one. For $R=0$
take $U=Hu$ with $F_iU=\spanC\{\partial^j u:0\le j\le 2i\}$ for
$i\ge0$ and zero otherwise. For $f\ne0$, the degree of the value
on $\partial^{2i}u$ grows as $2i+\deg f_\mu(u)$, violating
\eqref{d:level} for each fixed $q$.

Even finite-dimensional levels do not imply locality of the filtered
dual in infinite rank. Let $R=Ha$ be abelian, $\deg a=1$, and take a
free basis $u_i,v_i$ of degrees $2i+1,i+1$ for $i\ge1$. Set
$a_\lambda u_i=\lambda^i v_i$, $a_\lambda v_i=0$. The twofold actions
vanish and the mode of order $i$ lowers degree by $i$. On derivatives
the factor $(\partial+\lambda)^k$ adds at most $k$ to the sum of
order and output level. The action is polynomial on every vector.
The functional given by $f_\mu(u_i)=0$, $f_\mu(v_i)=\mu^i$ lies in
$F_1U_1^*$, but $(a_\lambda f)_\mu(u_i)=-\lambda^i(\mu-\lambda)^i$
has unbounded $\lambda$-degree as $i$ varies.
\end{example}

For a subspace $D\subseteq U^{*c}$ put
$D^\perp=\{u\in U:f_\mu(u)=0\ \text{for all } f\in D\}$.
Use the notation $Q_sU=(U_s^*)_s^*$. The maps
\begin{equation}\label{d:maps}
 \iota_U:U\longrightarrow(U^{*c})^{*c},\qquad
 b_U:U\longrightarrow Q_s U,\qquad
 u\longmapsto\big(f\longmapsto f_{-\mu}(u)\big)
\end{equation}
use the respective duals as domains of the resulting functionals.
We suppress $s$ on $b_U$.

\begin{theorem}[Reduction to the filtered bidual]\label{d:bidual}
The maps in \eqref{d:maps} are natural $R$-maps with kernels
$(U^{*c})^\perp$ and $(U_s^*)^\perp$, respectively, and $b_U$ is
filtered. If $U$ has finite rank, both maps are surjective.
In that case $\iota_U$ is an isomorphism precisely when $U$ is
finite free, and $b_U$ is a filtered isomorphism precisely when
$U$ is finite free with a basis filtration. For every filtered $N$
and every $h$, finite rank of $U$ suffices for filtered isomorphisms
\begin{align*}
 T_h(U,N)&\xrightarrow{\ T_h(b_U,\id)\ }T_h(Q_sU,N),&
 T_h(N,U)&\xrightarrow{\ T_h(\id,b_U)\ }T_h(N,Q_sU),\\
 (Q_sU)_s^*&\xrightarrow{\ b_U^*\ }U_s^* .
\end{align*}
\end{theorem}
\begin{proof}
In \eqref{d:maps}, translating $f$ multiplies the value by $\mu$ and
translating $u$ multiplies it by $-\mu$. Equivariance follows from
\[
 (a_\lambda b_U(u))_\mu(f)
 =-(a_\lambda f)_{-\mu+\lambda}(u)=f_{-\mu}(a_\lambda u)
\]
on either domain. Precomposition gives naturality, the kernels
follow from evaluation and the bound in \eqref{d:level} is symmetric
in the levels of $u$ and $f$.

Suppose $U$ has finite rank and take $D=U^{*c}$ or $U_s^*$.
Put $Y=U/D^\perp$. Evaluation embeds $Y$ into $D^{*c}$, which
is finite free by Proposition~\ref{d:local}. Thus $Y$ is finite free.
Since also $D\subseteq Y^{*c}$, the two modules $D,Y$ have equal rank.
The quotient $Y^{*c}/D$ is torsion. If a nonzero polynomial multiple
of a functional on $Y$ belongs to $D$, so does the functional itself.
For the full dual this follows by pullback to $U$. For the filtered
dual it follows on pulling back from additivity of degree under
multiplication by a nonzero polynomial in $-\mu$. Hence $D=Y^{*c}$.
The ordinary bidual map for $Y$ takes a finite basis to its bidual
basis. This proves surjectivity onto $D^{*c}$, which for $D=U_s^*$
equals $D_s^*$ by Proposition~\ref{d:local}. The criteria for
isomorphism follow since the two targets are finite free, the
second has a basis filtration and taking the dual degrees twice
recovers the original degrees. Moreover $b_U^* b_{U_s^*}=\id$
by evaluation, and $b_{U_s^*}$ is a filtered isomorphism.

For the product let $I$ have inputs $U,N$ and target $W\in\mathcal C_h$.
Fix $v\in F_jN$. For $k\in\Z$ and a linear functional $\ell$ on $W$
annihilating $F_{k-1}W$ we have
\begin{equation}\label{d:probe}
 f_\mu(u)=\ell(I_{-\mu}(u,v)),\qquad f\in F_{j+s-k}U_s^* .
\end{equation}
Indeed translation multiplies the value by $\mu$ and on $F_iU$
the coefficients of order $n\ge i+j-k$ are killed by $\ell$.
Taking $k=h$ allows every $\ell$, so $I$ vanishes on $\ker b_U$
in its first entry. It descends algebraically to $Q_s U,N$, since
$b_U$ is onto. If $b_U(u)\in F_i Q_s U$, evaluating it on
\eqref{d:probe} bounds the degree there by $i+j-k-1$. For a given
$n$ take $k=i+j-n$. All such $\ell$ kill $I_{(n)}(u,v)$, placing
this vector in $F_{i+j-n-1}W$ by separation in $W/F_{k-1}W$.
Thus the descended operator is filtered. Its translation and action
identities follow by surjectivity. The universal property proves
the first product isomorphism, and transposition proves the second.
\end{proof}

For finite $U$, the kernel of $\iota_U$ is $\Tor U$. Indeed every
functional vanishes on torsion by multiplication by its annihilating
polynomial in $\mu$, and $U/\Tor U$ is finite free. Finite rank alone
does not suffice for this kernel formula. The torsion-free module
$\C[\partial,\partial^{-1}]$ of rank one has zero full dual, since
every value would be divisible by all powers of $\mu$.
Also, $Q_s$ need not retain an anchor. For $R=0$, $U=Hu$ with
$F_iU=0$ for $i<1$ and $F_iU=\spanC\{\partial^j u:0\le j\le i\}$
for $i\ge1$, the dual generator has degree $s+1$ and the bidual
generator degree zero. The map $b_U$ is bijective but fails strictness.

\subsection{Annihilators and polynomial kernels}
Write $\mathcal F=\mathcal F_1(M,N)$, $L_h=F_{h-1}\mathcal F$ and
$q:\mathcal F\to T=T_h(M,N)$ for the quotient in \eqref{eq:binary}.
For $F\in T^{*c}$ set
\[
 B_\mu^F(u,v;\gamma)=F_\mu(u\boxtimes^h_\gamma v).
\]
The order bound in $\gamma$ reflects the product. A bound on total
degree reflects the dual filtration.

\begin{proposition}\label{d:ann}
Precomposition with $q$ gives identifications of $R$-modules
\[
 T^{*c}\simeq K_h^\perp
 =\{G\in\mathcal F^{*c}:G_\mu(K_h)=0\},\qquad
 T_s^*\simeq K_h^\perp\cap\mathcal F_s^*,
\]
with the induced filtration on the second space. The kernels $B^F$
are precisely the bilinear maps into $\C[\mu,\gamma]$ with
\begin{align}
 B_\mu(\partial u,v;\gamma)&=-\gamma B_\mu(u,v;\gamma),&
 B_\mu(u,\partial v;\gamma)&=(\mu+\gamma)B_\mu(u,v;\gamma)
                                                      \label{d:sesq}
\end{align}
whose coefficient functional belongs to $K_h^\perp$. On all
$u\in F_i M$, $v\in F_j N$, one has
\begin{align}
 \deg_\gamma B^F_\mu(u,v;\gamma)&\le i+j-h-1,\label{d:order}\\
 F\in F_p T_s^*\quad&\Longleftrightarrow\quad
 \deg_{\mu,\gamma} B^F_\mu(u,v;\gamma)\le p+i+j-s-2
                     \quad\text{for all such data}.\label{d:total}
\end{align}
A functional $G\in\mathcal F^{*c}$ lies in $K_h^\perp$ exactly when
every finite word of modes applied to $G$, including the empty word,
annihilates $L_h$.
\end{proposition}
\begin{proof}
A functional vanishing on $K_h$ factors uniquely through $q$, and
$q$ maps every level onto the corresponding level. The identities
\eqref{d:sesq} give the relations \eqref{eq:xtranslation} after
replacing output translation by $\mu$. Thus they define a conformal
functional on $\mathcal F$ by assigning the coefficient of order $n$
in $\gamma$ to $x_n(u,v)$. The bound \eqref{d:order} follows from
$q(L_h)=0$. By \eqref{eq:coefficient-level} the dual level tests the
$\mu$-degree of this coefficient against $p+i+j-n-s-2$. Adding $n$
gives precisely \eqref{d:total}. Transposition of the action gives
\begin{equation}\label{d:kernel-action}
 B_\mu^{a_\lambda F}(u,v;\gamma)
 =-B^F_{\mu-\lambda}(a_\lambda u,v;\gamma+\lambda)
  -B^F_{\mu-\lambda}(u,a_\lambda v;\gamma).
\end{equation}
All identities here are coefficientwise in $\lambda$.

Stability of $K_h$ gives necessity of the word condition. Conversely
let $Z$ be the common annihilator in $\mathcal F$ of all the indicated
translates of $G$. It contains $L_h$ and is stable under translation.
For any of these functionals $D$ and any $z\in Z$ one has
$D_\mu(a_\lambda z)=-(a_\lambda D)_{\mu+\lambda}(z)=0$, since each
coefficient of $a_\lambda D$ is in the family. Only finitely many
modes enter each order of the substitution. Thus $K_h\subseteq Z$,
and the empty word gives the assertion.
\end{proof}

The full dual of $\mathcal F$ can contain series in $\gamma$. For
$M=Hu$, $N=Hv$ one may assign the value $1$ to each $x_n(u,v)$ by
Lemma~\ref{l:free}. This gives $\sum_{n\ge0}\gamma^n/n!$. If $R=Ha$
is abelian with $a_\lambda u=u$, $a_\lambda v=0$, all generators in
degree one, these actions commute and satisfy the bounds by
sesquilinearity. Formula~\eqref{eq:xaction} gives the same series
with a minus sign in $\lambda$ upon evaluating $a_\lambda G$ on
$x_0(u,v)$. Thus locality of the inputs need not pass to the full
dual of the preliminary module.

\begin{remark}[Currying scalar kernels]\label{d:curry}
For fixed $u$ the formula
\[
 [\phi^F_\mu(u)]_\nu(v)=B^F_\mu(u,v;\nu-\mu)
\]
defines a polynomial in $\mu$ with coefficients in $N^{*c}$
precisely when its $\mu$-degree is bounded independently of $v$.
Indeed, translation of $v$ contributes $\nu$ and translation of $u$
contributes $\mu-\nu$, giving the two conformal linearity identities.
Finite rank of $N$ suffices by the denominator argument of
Proposition~\ref{d:local}, now with multiplier $P(\nu)$. Under this
uniformity condition, $F\in F_p T_s^*$ is equivalent to
$\phi^F\in F_p\Chom_{\mathrm{filt}}(M,N_s^*)$.
The linear change of variables preserves total degree, and the
coefficient at $\mu^k$ on $F_i M$ must lie in $F_{p+i-k-1}N_s^*$
by \eqref{d:total}. This currying retains a variable absent from
a morphism $T\to\mathbf1_h$.

For example, take $R=0$, $h=s=1$, $M=Hu$ of degree one and
$N=\bigoplus_{j\ge1} Hv_j$ with $\deg v_j=j+1$. The prescriptions
$B_\mu(u,v_j;\gamma)=\mu^j$ give $F\in F_1T_1^*$ by
\eqref{d:sesq}--\eqref{d:total}. Indeed the order bound on the basis
extends to all derivatives and $K_1=HL_1$. The required uniformity
fails.
\end{remark}

\subsection{The diagonal realization}
Equip $M^{*c}\otimes_\C N^{*c}$ with the sum of the translations and
the sum of the actions on its two factors. Sesquilinearity follows
by expanding the action on that sum of translations. The two terms
with actions in different factors cancel in the commutator, so this
is a formal $R$-module. Put $x=-\gamma$, $y=\mu+\gamma$. Define
$\Phi$ by the coefficient functional of the kernel
\begin{equation}\label{d:phi}
 B_\mu(u,v;\gamma)=f_x(u)g_y(v),\qquad
 \Phi(f\otimes g)\in\mathcal F^{*c}.
\end{equation}
Call finite sums of such kernels \emph{separated}.

\begin{theorem}[Diagonal realization]\label{t:diagonal}
The map $\Phi$ is an injective $R$-map in every rank. For finite-rank
$M,N$ the module $T=T_h(M,N)$ is finite and
\begin{equation}\label{d:realization}
 T_s^*=T^{*c}\simeq
 \{z\in M^{*c}\otimes_\C N^{*c}:\Phi(z)_\mu(K_h)=0\}.
\end{equation}
The identification on the right is one of conformal modules. In
every rank, level $p$ of the separated part is the intersection of
the right side of \eqref{d:realization} with
\begin{equation}\label{d:conv}
             \sum_{r+t\le p+s} F_r M_s^*\otimes_\C F_t N_s^* .
\end{equation}
\end{theorem}
\begin{proof}
The two factors in \eqref{d:phi} satisfy \eqref{d:sesq} together, and
the sum of their translations acts by $-x-y=-\mu$. The two terms of
\eqref{d:kernel-action} shift $x$ and $y$ respectively by $-\lambda$,
giving equivariance already on the preliminary module. In a
presentation $\sum_\ell f_{\ell,x}(u)g_{\ell,y}(v)$ take the $f_\ell$
linearly independent over $\C$. If the sum vanishes, comparison of
the coefficients in $y$ for each $v$ gives $g_\ell=0$ for every
$\ell$. This proves injectivity.

In finite rank Theorem~\ref{d:bidual} replaces the two inputs by
$Q_sM,Q_sN$ with finite basis filtrations. The product is finite by
Proposition~\ref{p:binary}. For any functional in its full dual, the
matrix of kernels on the two bases is a finite matrix in $\C[x,y]$.
Each monomial times a matrix unit is separated, using powers of
$-\partial$ on the two dual basis elements. The resulting sum agrees
on all inputs by \eqref{d:sesq}. Pulling back along the two bidual
maps gives a separated presentation with factors in $M_s^*,N_s^*$.
Such a finite sum satisfies \eqref{d:total} for some $p$ by adding
the bounds \eqref{d:level}. Proposition~\ref{d:ann} proves the
identification, and the full dual of the conformal module $T$ is
local by Proposition~\ref{d:local}.

For the precise levels in arbitrary rank, adding the bounds gives
sufficiency of \eqref{d:conv}. Conversely take a nonzero separated
kernel satisfying \eqref{d:total} and choose a presentation of
minimum length. Both families of factors are linearly independent.
On the span of the $g_\ell$ the coefficient evaluations
$g\mapsto[y^b]g_y(v)$ separate points, so they span its vector
space dual by finite dimensionality. Each $f_\ell$ is therefore a
finite linear combination of the functions
$[y^b]B_{x+y}(-,v;-x)$. For $v\in F_jN$ their $x$-degrees on $F_iM$
are bounded by $p+i+j-s-2-b$ since the variable change preserves
total degree. Hence $f_\ell\in M_s^*$. Using the evaluations
$f\mapsto[x^a]f_x(u)$ gives the bound $p+i+j-s-2-a$ in $y$ on
$F_jN$ for $u\in F_iM$ and yields $g_\ell\in N_s^*$.

Equip the two finite spans with the induced filtrations. These are
separated by \eqref{d:level} evaluated on any input with nonzero
value. In adapted bases take $d$ maximal among the sums of levels of
nonzero tensor components. Choose $r+t=d$ with a nonzero component
on the tensor product of the corresponding graded pieces. On the
first graded piece the linear forms
\[
             f\longmapsto [x^{r+i-s-1}]f_x(u),\qquad u\in F_iM,
\]
as $i,u$ vary, separate points by \eqref{d:level}, interpreting
negative coefficient indices as zero. The forms
$g\mapsto[y^{t+j-s-1}]g_y(v)$, $v\in F_jN$, do so on the second.
Some pair of these forms detects the chosen component. No other
pair of levels contributes at this bidegree, since the two levels
would have to be at least $r,t$ respectively. By \eqref{d:total},
$d+i+j-2s-2\le p+i+j-s-2$, proving \eqref{d:conv}.
\end{proof}

\begin{example}\label{d:separated}
For $R=0$, $h=s=1$, take free bases $u_i,v_j$ indexed by positive
integers, all in degree one. The matrix $B_\mu(u_i,v_j;\gamma)
=\delta_{ij}$ satisfies the order and total degree bounds for $p=1$
on the basis and hence on all derivatives. It descends since
$K_1=HL_1$. A sum of $m$ separated kernels would have rank at most
$m$ on every finite submatrix at $x=y=0$, which is impossible.
Even in rank one the annihilator condition concerns the entire sum.
For generators of degree one a separated simple kernel descending
at $h=1$ must be constant on the generators, since the two degrees
in $\gamma$ add. Yet $x+y=\mu$ descends there.
\end{example}

\subsection{A Virasoro obstruction independent of refiltration}

Use $M_{\Delta,\alpha}=Hu$ with
$L_\lambda u=(\partial+\alpha+\Delta\lambda)u$ as in
Section~\ref{sec:saturation}. We compare the two products even
after forgetting their filtrations.

\begin{theorem}\label{t:weights}
Let $M=M_{\Delta,\alpha}$, $N=M_{\Delta',\beta}$ with the basis
filtrations assigning both generators degree one. Then
\begin{align*}
 T_1(M,N)^{*c}&\simeq M_{2-\Delta-\Delta',-\alpha-\beta},\\
 T_1(M^{*c},N^{*c})&\simeq M_{1-\Delta-\Delta',-\alpha-\beta}
\end{align*}
with the basis filtrations assigning both dual generators degree one
in the second line.
For every pair of compatible exhaustive filtrations on
$M^{*c},N^{*c}$ and every $b\in\Z$,
$T_b(M^{*c},N^{*c})$ fails to be isomorphic to $T_1(M,N)^{*c}$
as a Virasoro module.
\end{theorem}
\begin{proof}
For two degree-one generators $u,v$, the universal value at bound
one is constant, say $w$. The intertwining identity forces
\[
 L_\lambda w=(\partial+\alpha+\beta+
                          (\Delta+\Delta'-1)\lambda)w.
\]
The free rank-one module with this action and generator of degree
one realizes that value. Extending by the multipliers $-\gamma$
and $\partial+\gamma$ preserves the bound, and on derivatives of
orders $i,j$ both sides of the intertwining identity acquire the
factor $(-\gamma)^i(\partial+\gamma+\lambda)^j$. Thus there are no
further relations. Since
$(L_\lambda u^*)_\mu(u)=-(\mu-\lambda+\alpha+\Delta\lambda)$,
the full dual has parameters $1-\Delta,-\alpha$. This gives both
displayed formulas.

For an arbitrary filtration on a rank-one module $Hz$ define
\[
 c_z=\inf\{i-\deg P:0\ne P\in\C[t],\ P(\partial)z\in F_i(Hz)\}
               \in\Z\cup\{-\infty\}.
\]
By \eqref{d:level}, if $c_z=-\infty$ the filtered dual vanishes.
Otherwise it has basis generator of degree $s+1-c_z$ and the
filtered bidual has generator of degree $c_z$. Theorem~\ref{d:bidual}
therefore reduces the product in question either to zero or to the
basis filtrations of degrees $c_{u^*},c_{v^*}$ on the same modules.

For two rank-one Virasoro modules of basis degrees $d,e$ at bound
$b$, the product has basis the coefficients of orders
$0\le n\le d+e-b-1$ on the generators. Indeed $L_{(0)}$ on the
preliminary module is translation plus the sum of the two constant
parameters by \eqref{eq:xaction}. Each positive mode of $L$ preserves
$L_b$ by \eqref{eq:levels}. The identity
$L_{(m)}\partial=\partial L_{(m)}+mL_{(m-1)}$ for $m>0$ gives
stability of $HL_b$ by induction on the number of derivatives.
The modes of derivatives of $L$ are scalar multiples of modes of
$L$ or zero, so $K_b=HL_b$. Lemma~\ref{l:free} now gives the stated
basis. Rank one forces $d+e-b-1=0$, hence a constant universal
value with the weight in the second line of the theorem.
An isomorphism in rank one multiplies generators by a unit of $H$,
a nonzero constant, and therefore preserves the weight. The two
weights differ by one.
\end{proof}

\subsection{Scalar evaluation at two bounds}
Write $\mathbf1_s=\C\mathbf1$ with its single jump in degree $s$.
Both translation and the $R$-action are zero. We distinguish the
bound $h$ on the product from the degree $s$ on the scalar target.

\begin{theorem}[Evaluation]\label{t:eval}
Let $L\subseteq X^{*c}$ be an $R$-submodule with a given compatible
filtration. The prescription
\begin{equation}\label{d:eval}
      \ev_X(u\boxtimes^h_\gamma f)=f_{-\gamma}(u)\mathbf1
\end{equation}
induces an $R$-map $T_h(X,L)\to\mathbf1_s$ if and only if
$F_q L\subseteq F_q X_h^*$ for every $q$. It induces a filtered
$R$-map if and only if
\begin{equation}\label{d:max}
          F_q L\subseteq F_q X_{\max(h,s)}^*
                        \qquad(q\in\Z).
\end{equation}
For $L=X_h^*$ and $s=h$, evaluation is nonzero precisely when
$X_h^*\ne0$, in which case it is a strict surjection. In the reversed
order the scalar formula is $f_\gamma(u)\mathbf1$.
\end{theorem}
\begin{proof}
The two translations give the factors $-\gamma$ and $\gamma$.
The action identity is the cancellation
\[
 f_{-\gamma-\lambda}(a_\lambda u)+(a_\lambda f)_{-\gamma}(u)=0 .
\]
Hence the coefficients define an $R$-map on the preliminary module.
Its kernel is a submodule, so descent is equivalent to vanishing
on $L_h=F_{h-1}\mathcal F_1(X,L)$. For $u\in F_iX$, $f\in F_q L$
this requires vanishing at all orders $n\ge i+q-h$. Preserving the
levels of the target requires vanishing at $n\ge i+q-s$, by the
quotient filtration. Together these are \eqref{d:max}, including
when $s<h$ and the target is outside $\mathcal C_h$.

For $0\ne f\in X_h^*$ take its least level $q$, which exists by
testing \eqref{d:level} at one nonzero value. Failure of that bound
at $q-1$ gives $u\in F_iX$ with $\deg f_\mu(u)=i+q-h-1$. The
corresponding universal coefficient has level at most $h$ and
nonzero image. This proves strict surjectivity, and the zero-dual
case gives a zero product. For the reversed order transposition
substitutes $-\gamma-\partial$, which acts as $-\gamma$ on scalars.
\end{proof}

For a filtered $R$-map $g:X\to Y$ and fixed $h$, evaluation is
dinatural. On $T_h(X,Y_h^*)$ both sides of
\begin{equation}\label{d:dinat-eval}
       \ev_Y T_h(g,\id)=\ev_X T_h(\id,g^*)
\end{equation}
give $f_{-\gamma}(gu)\mathbf1$ on the universal polynomial.
For $X\in\mathcal C_p$ the corresponding second anchor $h+1-p$ is
available exactly when $F_{h-p} X_h^*=0$. This holds under
\eqref{eq:S}, since by Theorem~\ref{t:sat} such a functional vanishes
on $F'_pX$ and hence on $X$. For a basis filtration the criterion is
equivalent to all basis degrees being $p$. Indeed, a basis vector
of degree $d>p$ has a coordinate functional in degree $h+1-d\le h-p$,
whereas generation in degree $p$ gives \eqref{eq:S}.
More generally, for finite-rank $X$ the criterion is
$Q_hX=HF_p Q_hX$, with no requirement that $F_{p-1}Q_hX=0$.
Indeed a basis of $X_h^*$ of degrees $d_i$ gives a basis of
$Q_hX$ of degrees $h+1-d_i$. Generation of this free module by
level $p$ says that all $d_i$ are at least $h+1-p$, equivalent
to $F_{h-p}X_h^*=0$.

If $g$ shifts levels by at most $p'-p$ between anchors $p,p'$, so
does $g^*$ by \eqref{d:level}. Whenever both dual anchors are
available, put $\delta=p'-p$. The anchored version has mixed source
$T_{h-\delta}(X,Y_h^*)$ and reads
\[
 \ev_Y\circ(g\boxtimes\id_{Y_h^*})
       =\ev_X\circ(\id_X\boxtimes g^*) .
\]
The two intermediate products have anchor $h$. Each map out of the
mixed source shifts levels by at most $\delta$, and equality again
holds coefficientwise.

\subsection{Reverse maps and sections}
For $T=T_h(X,X_h^*)$ evaluation at $\mathbf1$ identifies
\begin{equation}\label{d:reverse}
 \Hom_R(\mathbf1_h,T)=\ker(\partial:T\to T),\qquad
 \Hom_{R,\mathrm{filt}}(\mathbf1_h,T)=F_hT\cap\ker\partial .
\end{equation}
Indeed $\partial w=0$ implies $(\partial+\lambda)a_\lambda w=0$.
The highest coefficient of a nonzero polynomial survives multiplication
by $\partial+\lambda$, so $a_\lambda w=0$ by locality in $T$.
The map is a section exactly when $\ev_X(w)=\mathbf1$.
For $X=M_{\Delta,\alpha}$ of degree one and $h=1$ the computation in
Theorem~\ref{t:weights} gives $T=M_{0,0}=He$ and
$\ev_X(P(\partial)e)=P(0)\mathbf1$. The strict surjection has no
section even without the filtration condition.

\begin{example}[A unique section]\label{d:section}
We revisit the product in \cite[Example~5.5]{II}, identify the second
factor with the filtered conformal dual of the first, and show that
scalar evaluation has a unique section.
Take $R=Ha$ abelian with $\deg a=3$, $X=Hu\oplus Hv$ with basis
degrees one, and $h=1$. Set
\[
 a_\lambda u=\partial^2 v,\qquad a_\lambda v=0,\qquad
 a_\lambda u^*=0,\qquad a_\lambda v^*=-(\partial+\lambda)^2 u^* .
\]
The last pair gives the contragredient on $X_1^*$, since evaluation
of $a_\lambda v^*$ on $u$ gives $-(\mu-\lambda)^2$. Twofold actions
vanish, and the total degrees on generators are at most two, as
required by the bounds.

For a filtered operator with target $W\in\mathcal C_1$, the values
on pairs of generators are constants, denoted by $I$. One obtains
\begin{align*}
 a_\lambda I(u,u^*)&=(\gamma+\lambda)^2 I(v,u^*),\\
 a_\lambda I(u,v^*)&=(\gamma+\lambda)^2 I(v,v^*)
                   -(\partial+\gamma+\lambda)^2 I(u,u^*).
\end{align*}
The quadratic terms in $\gamma$ give $I(v,u^*)=0$ and
$I(v,v^*)=I(u,u^*)=w$. The linear term gives $\partial w=0$.
The remaining equations give zero action on $w$ and $y=I(u,v^*)$.
On the pairs with first argument $v$ the right sides are zero and
$-(\partial+\gamma+\lambda)^2 I(v,u^*)=0$. Conversely these
conditions on $w,y\in F_1W$ suffice. Extending to derivatives by
\eqref{eq:translations} puts order $n$ on derivatives of orders
$i,j$ in $F_{1+i+j-n}W$, and both sides of \eqref{eq:intertwining}
acquire the same factor $(-\gamma)^i(\partial+\gamma+\lambda)^j$.
It follows that
\[
 T_1(X,X_1^*)=\C e\oplus H z,\qquad \partial e=0,\qquad
 a_\lambda e=a_\lambda z=0,
\]
with generators of degree one corresponding to $w,y$ respectively.
Evaluation takes $e$ to $\mathbf1$ and $z$ to zero, so
$\mathbf1\mapsto e$ is the unique section by \eqref{d:reverse}.

This calculation also shows the need for all the relations in
Proposition~\ref{d:ann}. The separated kernel of $v^*\otimes b_X(u)$
for $s=1$ equals one on $(v,u^*)$ and zero on the other basis pairs.
It satisfies \eqref{d:order} on every input by \eqref{d:sesq}, yet it
takes the value one on $x_0(v,u^*)\in K_1$.
\end{example}

\subsection{Dinatural families of reverse maps}
Fix $h$. A family $\eta_X:\mathbf1_h\to T_h(X,X_h^*)$ of filtered
maps is dinatural on a full subcategory if for every morphism
$g:X\to Y$ therein one has
\begin{equation}\label{d:dinat}
 T_h(g,\id_{X_h^*})\eta_X=T_h(\id_Y,g^*)\eta_Y
       \qquad\text{in }\Hom_{R,\mathrm{filt}}
                         (\mathbf1_h,T_h(Y,X_h^*)).
\end{equation}
This condition does not require a monoidal unit.

\begin{proposition}\label{d:family}
For $h=1$ the space of dinatural families on the full subcategory
of finite direct sums of $X$ in Example~\ref{d:section} is
one-dimensional. No such family consists of sections, even on the
nonempty sums.
\end{proposition}
\begin{proof}
Set $Du=v$, $Dv=0$, extending $H$-linearly. Filtered endomorphisms
are constant matrices on the generators. They must commute with $D$
because the action there is $\partial^2D$ and $X$ is free. These
matrices are exactly $g=d\id+cD$, and
$T_1(g,\id)e=d e=T_1(\id,g^*)e$ by the values on $(u,u^*)$ and
$(v,u^*)$. Duals distribute over finite sums by restriction, and the
product is additive. Write $e_{ij}$ for the copy of $e$ in the block
$(i,j)$ of $T_1(X^{\oplus n},(X^{\oplus m})_1^*)$. For $n=m$ put
$\eta_{X^{\oplus m}}(\mathbf1)=\sum_i e_{ii}$. For a rectangular map
with entries $d_{ij}\id+c_{ij}D$, the two sides of \eqref{d:dinat}
have block $d_{ij}e_{ij}$. Conversely \eqref{d:reverse} forces the
component at $X$ to be a multiple $c'e$ of $e$. Dinaturality for the
inclusions of each summand then fixes every column, giving
$c'\sum_i e_{ii}$. Its evaluation is $mc'\mathbf1$, which cannot
equal $\mathbf1$ for both $m=1$ and $m=2$.
\end{proof}

\begin{theorem}[Global vanishing]\label{t:vanishing}
Every dinatural family \eqref{d:dinat} on the category of all
filtered $R$-modules is zero. The same conclusion holds on all
filtered conformal modules, on $\mathcal C_p$ for any $p$, and on
each of its full subcategories defined respectively by $X=HF_pX$,
\eqref{eq:D} or \eqref{eq:S}.
\end{theorem}
\begin{proof}
For an indeterminate $z$ put $X[z]=X\otimes_\C\C[z]$ with levels
$(F_iX)[z]$, translation $\partial_X+z$ and coefficientwise action.
Multiplication by $z$ preserves levels and commutes with the modes,
so these formulas preserve the module identities, filtration bounds,
anchors and locality whenever present. They preserve generation in
level $p$ as well, since $F_p(X[z])$ is stable under $z$ and one can
expand $\partial_X^k=((\partial_X+z)-z)^k$. Let $g:X[z]\to X$ be
the constant term, a filtered $R$-map.

For any filtered $N$, the map $T_h(g,\id_N)$ factors through
$T_h(X,N)[z]$ with this modified translation. The two maps are induced
by
\[
 (u z^j,v)\longmapsto z^j(u\boxtimes^h_{\gamma+z}v),
 \qquad\text{and by taking the constant term in }z.
\]
Indeed the first translation gives $-(\gamma+z)+z=-\gamma$, the
second gives $\partial_{T_h(X,N)}+z+\gamma$, and the action identity
follows by substitution. The coefficient of order $k$ uses only
orders at least $k$ before substitution, which preserves the bound.
For formal inputs the substitution is finite at every action order
because only finitely many input modes enter there and the operator
on each pair is polynomial. Translation on $T_h(X,N)[z]$ is injective
by the highest power of $z$. The image of $\mathbf1_h$ under $\eta_{X[z]}$ is killed by
translation, so its image in this intermediate module vanishes.
Thus the left side of \eqref{d:dinat} for $g:X[z]\to X$ is zero.

It remains to prove injectivity of
$T_h(\id_X,g^*):T_h(X,X_h^*)\to T_h(X,(X[z])_h^*)$.
This requires a separate argument since the product can lose
monomorphisms. For $f\in F_q(X[z])_h^*$ and $i\ge0$ put
\[
 f_{i,\mu}(u)=f_\mu(uz^i),\qquad
 (r_i f)_\mu(u)=\sum_{k\ge0}\frac1{k!}
                  \left(\frac{d}{d\mu}\right)^k f_{i+k,\mu}(u).
\]
On $F_jX$ all these polynomials before differentiation have degree
at most $q+j-h-1$, independently of $i,k$. The sum is finite on
each input. From
$f_{i,\mu}(\partial_X u)=\mu f_{i,\mu}(u)-f_{i+1,\mu}(u)$,
the terms differentiating $\mu$ cancel the terms from $f_{i+1}$.
Thus $r_i f\in F_q X_h^*$. Applying the same product rule to
$-\mu f_{i,\mu}$ gives the first of the identities
\begin{equation}\label{d:shift}
 r_i(\partial f)=\partial r_i f-r_{i+1}f,\qquad
 r_i(a_\lambda f)=a_\lambda(r_i f).
\end{equation}
The second follows because differentiation commutes with translation
of $\mu$ by $-\lambda$ and the action on $X[z]$ is coefficientwise.
At each order in $\lambda$ this uses finitely many modes on $u$, with
the preceding uniform degree estimate for each resulting vector.

Write $T=T_h(X,X_h^*)$ and set
\[
 W=\bigcup_{d\in\Z} F_dW,\qquad F_dW=\prod_{i\ge0}F_dT,\qquad
 \partial_W=\partial_T-\sigma,\quad
 \sigma((w_i)_i)=(w_{i+1})_i ,
\]
with $\partial_T$ and all modes acting coordinatewise. The shift
commutes with these operators and preserves each level, so
$W\in\mathcal C_h$. In particular its action is uniformly local
across the coordinates of each element. The formula
\[
       (u,f)\longmapsto (u\boxtimes^h_\gamma r_i f)_{i\ge0}
\]
is polynomial with coefficients in the required levels of $W$ by
the uniform estimate. Its translations are $-\gamma$ and
$\partial_T-\sigma+\gamma$, and the action identity holds in each
coordinate by \eqref{d:shift}. The resulting map to $W$ composed
with $T_h(\id_X,g^*)$ sends $t$ to $(t,0,0,\ldots)$, since
$r_0g^*=\id$ and $r_i g^*=0$ for $i>0$. This proves the required
injectivity. Equation~\eqref{d:dinat} now gives $\eta_X=0$ in
the first four categories.

For either \eqref{eq:D} or \eqref{eq:S} the family restricts to zero
on modules generated at the anchor. The saturated module $SX$ lies
in that subcategory by Proposition~\ref{s:strict} and \eqref{eq:S}.
Apply \eqref{d:dinat} to $j_X:X\to SX$.
Then $T_h(j_X,\id)\eta_X=0$ and $T_h(j_X,\id)$ is an isomorphism
by Theorem~\ref{t:sat}. This proves the remaining assertions.
\end{proof}

The proof uses all powers of $z$ in each nonzero level. In general
$X[z]$ lies outside the finite-rank category and outside the category
of modules with finite-dimensional levels.

\subsection{Independent families on the full finite-rank category}

The use of infinite rank in Theorem~\ref{t:vanishing} is essential.
We use $gc_1$ with the filtration and action on $V$ of
Section~\ref{ex:gc}. The construction uses a first-order coefficient
to correct a sum of constant coefficients.

\begin{theorem}\label{d:finitefamily}
For $R=gc_1$ and each fixed $h$ there are two linearly independent
dinatural families \eqref{d:dinat} on the full category of filtered
modules of finite rank, even allowing formal actions. Their restrictions
to the finite objects of $\mathcal C_p$ are independent for every $p$.
\end{theorem}
\begin{proof}
First work on the full subcategory of finite free modules $M$ with
basis filtrations of arbitrary integer degrees. Denote the constant
polynomial of $gc_1$ by $a=1$, and set
\[
 C=a_{(0)},\qquad D=a_{(1)},\qquad L=x_{(0)},\qquad A=(x^2)_{(0)}
\]
on $M$. The bracket $[a_\lambda x^r]=x^r-(x-\lambda)^r$ implies
that $C$ commutes with all modes. Taking the coefficient of
$\lambda$ in the commutator of $a_\lambda$ with the zero modes of
$x$ and $x^2$ gives
\[
 [D,L]=C,\qquad [D,A]=2L,\qquad [D,\partial]=C,
\]
where the last equality follows from sesquilinearity. Zero modes
commute with $\partial$.

Fix $\epsilon\in\{1,-1\}$. The operator $C$ preserves levels, and some
finite-dimensional level contains the generators. An annihilating polynomial of its restriction
therefore annihilates $C$ on all of $M$. Separating the factor
$(t-\epsilon)^k$ in this polynomial by B\'ezout's identity gives a
filtered splitting $M=M_\epsilon\oplus M'$ by polynomial projections
in $C$. Here $M_\epsilon$ and $M'$ are the kernel and image of
$(C-\epsilon\id)^n$ for all sufficiently large $n$, so the splitting
is functorial. On $M_\epsilon$ the operator $C$ is invertible with
inverse polynomial in $C$, preserving levels.

On $M_\epsilon$ put $T=C^{-1}D$, $E=L-\partial$, $U=\ker T$. Then
$[T,\partial]=\id$, $[T,E]=0$ and $T$ lowers levels by one. It is
locally nilpotent because the filtration is bounded below. We have
\begin{equation}\label{d:taylor}
 M_\epsilon=H\otimes U,\qquad
 F_i M_\epsilon=\bigoplus_{k\ge0}\partial^k(F_{i-k}M_\epsilon\cap U)
\end{equation}
under multiplication. Indeed
$P=\sum_{k\ge0}(-\partial)^k T^k/k!$ preserves levels and $TP=0$ by
$[T,\partial]=\id$. Expansion gives
$\sum_{j\ge0}\partial^j P T^j/j!=\id$, since the coefficient of
$\partial^n T^n$ is $\sum_{k=0}^n(-1)^k/(k!(n-k)!)$.
All sums are finite on each vector. Applying the highest power of
$T$ in a putative relation among translates of $U$ isolates the top
coefficient times its factorial. This proves directness and the level
formula. In particular $U$ is finite dimensional.

The operators $C^{-1}$ and $E$ preserve $U$ and increase its levels
by at most zero and one, respectively. Since
$[T,A]=2C^{-1}(\partial+E)$, the operator
$A-C^{-1}(\partial^2+2\partial E)$ commutes with $T$ and $\partial$.
It is the extension of an endomorphism $B$ of $U$. Thus in
\eqref{d:taylor} the zero mode $A$ has polynomial matrix
\[
              A(t)=t^2 C^{-1}+2t C^{-1}E+B,
              \qquad t=\partial .
\]
Take an adapted basis $u_i$ of $U$ of degrees $d_i$ and extend the
dual basis $f_i$ by zero on $M'$. Its degrees in $M_h^*$ are
$h+1-d_i$ by \eqref{d:taylor}. For $Y\in\End_\C U$ put
\[
 \Phi_\gamma(Y)=\sum_i (Yu_i)\boxtimes^h_\gamma f_i
                   \quad\text{in } T_h(M,M_h^*)[\gamma].
\]
The sum is basis independent by invariance of $\sum_i u_i\otimes f_i$.
Write $\Phi_{(n)}$ for its coefficient of order $n$. The polynomials
$\Phi_\gamma(\id)$ and $\Phi_\gamma(C^{-1})$ are constant with values
in level $h$, and $\Phi_\gamma(C^{-1}E)$ has degree at most one
with linear coefficient in level $h$.

Apply the zero mode of $x^2$ to $\Phi_\gamma(\id)$. Its matrix on
the dual summand is $-A(-\partial)^{\mathsf t}$, by the formula for
the dual action at $\lambda=0$. In the first factor translation gives
$-\gamma$. In the second it gives $\partial+\gamma$, and moving the
transposed matrix across the sum exchanges its two indices. Hence,
with $\partial$ on the right acting on output coefficients,
\begin{align*}
 (x^2)_{(0)}\Phi_\gamma(\id)
  &=\Phi_\gamma(A(-\gamma))-\Phi_\gamma(A(-\partial-\gamma))\\
  &=-(\partial^2+2\gamma\partial)\Phi_\gamma(C^{-1})
                      +2\partial\Phi_\gamma(C^{-1}E).
\end{align*}
Here $\Phi_\gamma$ is extended to polynomial matrices coefficientwise.
The left side is constant in $\gamma$. Its linear coefficient thus
gives $\partial w_M=0$ for
\[
             w_M=\Phi_{(0)}(C^{-1})-\Phi_{(1)}(C^{-1}E).
\]
By \eqref{d:reverse} this defines a filtered reverse map.

A morphism $g:M\to N$ preserves the two summands and restricts
to a linear map $g_0:U_M\to U_N$ intertwining $C^{-1}$ and $E$.
By \eqref{d:taylor} it acts on $M_\epsilon$ by the
$H$-linear extension of $g_0$. For either $Y=C^{-1}$ or $C^{-1}E$,
the two mixed sums in \eqref{d:dinat} for $\Phi_\gamma(Y)$ are
the universal polynomial applied to the matrices $g_0Y_M$ and
$Y_N g_0$ in $U_N\otimes U_M^*$. These matrices coincide, proving
dinaturality for $w_M$.

For arbitrary finite-rank $X,Y$ use the natural isomorphism
\[
 \Theta_{X,Y}=T_h(b_X,b_{Y_h^*}):
 T_h(X,Y_h^*)\longrightarrow T_h(Q_h X,(Q_h Y)_h^*)
\]
of Theorem~\ref{d:bidual} with $s=h$. Define
$\eta_X^\epsilon(\mathbf1)=\Theta_{X,X}^{-1}(w_{Q_h X})$.
For $g:X\to Y$, applying $\Theta_{Y,X}$ to both sides of
\eqref{d:dinat} reduces the equality to the one just proved for
$Q_hg$, by naturality of the bidual maps. On the initial subcategory
this recovers $w_X$, since $b_X$ is an isomorphism there and
$b_{X_h^*}=(b_X^*)^{-1}$. No preservation of anchors by $Q_h$ is
needed.

To distinguish the two families, assign basis degree $p$ to the
generator of $V$ and to that of $V^{*c}$. Their actions on the
respective generators are
\[
 (x^r)_\lambda v=(\partial+\lambda)^r v,\qquad
 (x^r)_\lambda v^*=-(-\partial)^r v^*.
\]
Indeed the second expression evaluated on $v$ gives $-\mu^r$.
Both actions have total degree $r$ and respect these filtrations.
On either generator $u$ we have $Du=Eu=0$, and $C$ acts by $1$ on
$V$ and by $-1$ on $V^{*c}$. For the matching sign the component is
$\epsilon^{-1}u\boxtimes^h_{(0)}u^*$, with scalar evaluation
$\epsilon^{-1}\mathbf1$. For the other sign the component vanishes.
This proves independence on the indicated categories.
\end{proof}

\section{The algebra of a unit}\label{sec:units}

Write $\mathcal S_{\mathrm{frk}}$ for the full subcategory of
$\mathcal S$ of finite $H$-rank. A \emph{unital sector} will mean a
nonzero full replete subcategory of $\mathcal S_{\mathrm{frk}}$,
closed under $\boxtimes$, with a unit $E$ for the canonical
associator and symmetry of Theorem~\ref{t:coherence}. Thus it contains
every object isomorphic to one of its objects. Its left and right
unitors $\ell_X$ and $\rho_X$ are natural filtered isomorphisms
satisfying the triangle, $\ell_E=\rho_E$ and
$\rho_X=\ell_X\tau_{X,E}$. We impose neither abelianity nor rigidity.

The existence of a unit already restricts the filtration. If $X$ belongs to
such a sector, Theorem~\ref{t:gen} applied to $E\boxtimes X$ and the
isomorphism $\ell_X$ give
\begin{equation}\label{u:levels}
 F_{1+k}X=\sum_{j=0}^k\partial^j F_1X\quad(k\ge0),
 \qquad X=H F_1X .
\end{equation}
In particular the sector lies in $\mathcal D$. Applying
Theorem~\ref{t:gen} again with the original initial levels now
shows that $F_1X$ is spanned by the images under $\ell_X$ of the
constant products of $F_1E$ and $F_1X$, with
\[
 \dim_{\C} F_1X\le (\rank E)(\rank X).
\]
This is the dimension estimate of \cite[Corollary~5.2]{II} once
\eqref{eq:D} has been recovered.

\subsection{Data on the initial level}

For a finite-dimensional complex vector space $U$ put
$\mathsf X(U)=H\otimes U$ with $F_0=0$ and
$F_{1+k}=\bigoplus_{j=0}^k\partial^j U$ for $k\ge0$.
We specify the possible actions on these spaces before proving
that all objects of a unital sector have this form.

\begin{definition}\label{u:data}
Let $A$ be a nonzero finite-dimensional commutative associative
unital $\C$-algebra. Consider complex linear assignments on $R$
\[
 a\longmapsto b_a(\lambda)\in A[\lambda],
 \qquad a\longmapsto D_a(\lambda)\in\operatorname{Der}_{\C}(A)[\lambda].
\]
On a finite-dimensional unital $A$-module $U$, let $B_a^U(\lambda)$
denote multiplication by $b_a(\lambda)$. We consider complex linear
assignments $a\mapsto C_a^U(\lambda)\in\End_{\C}(U)[\lambda]$ with
\begin{equation}\label{u:connection}
 C_a^U(\lambda)(xu)=D_a(\lambda)(x)u+x C_a^U(\lambda)u
 \quad(x\in A,\ u\in U).
\end{equation}
On $A$ itself we take $C_a^A=D_a$.
All three assignments $b,D,C^U$ acquire a factor $-\lambda$ on
replacing $a$ by $\partial a$. For $a\in F_sR$ the required bounds are
\begin{equation}\label{u:degrees}
 \deg_\lambda b_a\le s-2,\qquad
 \deg_\lambda D_a,\ \deg_\lambda C_a^U\le s-1,
\end{equation}
where a negative bound forces zero.

In identities involving $a,d\in R$, use parameters $\lambda$ for $a$
and $\mu$ for $d$. The subscript $[a_\lambda d]$ means application
to its coefficients with parameter $\lambda+\mu$, retaining their
powers of $\lambda$. With these conventions the equations are
\begin{align}
 b_{[a_\lambda d]}&=D_a b_d-D_d b_a+(\lambda-\mu)b_a b_d,
       \label{u:b}\\
 C_{[a_\lambda d]}^U&=[C_a^U,C_d^U]
              +\lambda B_d^U C_a^U-\mu B_a^U C_d^U .
       \label{u:c}
\end{align}
Let $A_0$ be the smallest unital subalgebra of $A$ containing all
coefficients of all $b_a$ and stable under all coefficients of
all $D_a$. We call $(A,b,D)$ \emph{admissible} if the above
requirements hold on $A$ and $A_0=A$. We call the latter condition
\emph{differential generation}. For fixed data on $A$, a module
$(U,C^U)$ is required to satisfy the stated conditions on $U$.
\end{definition}

\subsection{The product determined by the action}

The next calculation allows $A_0\subsetneq A$. This distinction will
be needed to prove differential generation from the unit axiom.

\begin{lemma}\label{u:balance}
Assume the conditions of Definition~\ref{u:data} except possibly
differential generation. The formula
\begin{equation}\label{u:affine}
 a_\lambda u=(\partial+\lambda)B_a^U(\lambda)u+C_a^U(\lambda)u
 \qquad(u\in U)
\end{equation}
defines a filtered conformal module $\mathsf X(U)$. For any two such modules
there is a natural identification
\begin{equation}\label{u:tensor}
 \mathsf X(U)\boxtimes \mathsf X(V)\simeq \mathsf X(U\otimes_{A_0}V),
 \qquad u\boxtimes_\gamma v\longmapsto u\otimes_{A_0}v .
\end{equation}
The action on the right uses $b,D$ over $A_0$ and the operator
induced by $C_a^U\otimes\id+\id\otimes C_a^V$ on $U\otimes_\C V$.
\end{lemma}

\begin{proof}
Extend \eqref{u:affine} by sesquilinearity. A term of $\lambda$-degree
$n$ on $U$ lies in $F_{s-n}\mathsf X(U)$ for $a\in F_sR$ by
\eqref{u:degrees}. Multiplying by $(\partial+\lambda)^j$ increases
the sum of level and parameter degree by at most $j$, proving the
bound on $\partial^j U$. To check Jacobi, put
$t=\partial+\lambda+\mu$ and suppress the superscript $U$.
The difference of the iterated actions on $U$ is
\[
 ((t-\mu)B_a+C_a)(tB_d+C_d)
 -((t-\lambda)B_d+C_d)(tB_a+C_a).
\]
The quadratic coefficient vanishes by commutativity. The linear
coefficient is multiplication by the right side of \eqref{u:b},
since $[C_a,B_d]$ is multiplication by $D_a b_d$. The constant
coefficient is the right side of \eqref{u:c}. This proves Jacobi
on $U$, and on $\partial^jU$ both sides acquire the factor $t^j$.

For $x\in A_0$ write $r_x(u,v)=xu\otimes v-u\otimes xv$.
The proposed sum of operators sends this relation to
\[
 r_x(C_a^U u,v)+r_x(u,C_a^V v)+r_{D_a x}(u,v),
\]
coefficientwise. It therefore descends and satisfies
\eqref{u:connection} over $A_0$. Its commutator with the corresponding
sum for $d$ is induced by the sum of the two commutators on the
complex tensor product. In the terms of \eqref{u:c} involving
$B_d$ or $B_a$, these multiplications may be taken on either factor
after passing to the quotient. This proves \eqref{u:c} on
$U\otimes_{A_0}V$. The bounds and translation laws are preserved,
and \eqref{u:b} holds in $A_0$. The first part of the proof gives
the asserted target module.

For any $W\in\mathcal C_1$, an intertwining operator into $W$ is
constant on $U\times V$, with a bilinear value $j(u,v)\in F_1W$.
The two translation laws determine all its values. Jacobi on
generators reads
\begin{align}
 a_\lambda j(u,v)
 &=-\gamma j(B_a^Uu,v)+(\partial+\gamma+\lambda)j(u,B_a^Vv)
       \notag\\
 &\hspace{12mm}+j(C_a^Uu,v)+j(u,C_a^Vv).
       \label{u:j}
\end{align}
The coefficient of $\gamma$ gives balance for each coefficient of
$b_a$. The $x\in A$ such that $j(xu,v)=j(u,xv)$ for all $u,v$ form
a unital subalgebra. For any such $x$, subtract \eqref{u:j} for
$(u,xv)$ from that for $(xu,v)$. The terms involving $B_a$ cancel
by commutativity and balance for $x$. By \eqref{u:connection} the
remaining equality is $j((D_ax)u,v)=j(u,(D_ax)v)$. Thus $j$ is
balanced over $A_0$.

For a balanced $j$, equation \eqref{u:j} says exactly that the
$H$-linear map $\mathsf X(U\otimes_{A_0}V)\to W$ induced by $j$ intertwines
the actions on generators. This map is filtered since $j$ takes
values in $F_1W$. Conversely, for any such filtered morphism the
formula
\[
 I_\gamma(\partial^i u,\partial^k v)
     =(-\gamma)^i(\partial+\gamma)^k j(u,v)
\]
gives the required operator. Its coefficient of order $n$ has level
at most $1+i+k-n$, and Jacobi follows from \eqref{u:j} by multiplying
both sides by $(-\gamma)^i(\partial+\lambda+\gamma)^k$.
This represents the full binary universal property, proving
\eqref{u:tensor}.
\end{proof}

\subsection{Reconstruction}

\begin{theorem}[Reconstruction from a unit]\label{t:unit}
Let $E$ be the unit of a unital sector. Then $A=F_1E$ has a
commutative unital algebra structure and determines admissible data
$(A,b,D)$. For every object $X$, the space $U=F_1X$ carries a unital
$A$-action and operators $C_a^U$ as in Definition~\ref{u:data}.
Translation gives a filtered isomorphism $\mathsf X(U)\simeq X$ for the
action \eqref{u:affine}. Under these identifications the tensor
product is \eqref{u:tensor} over $A$, and both unitors are given by
the $A$-action on the initial level.
\end{theorem}

\begin{proof}
For $x,y\in A$ and $u\in U$, define
\[
 xy=\ell_E(x\boxtimes_\gamma y),\qquad
 xu=\ell_X(x\boxtimes_\gamma u).
\]
These products are constant. Transposition and the identities of
the unitors give $xy=yx$ and $\rho_X(u\boxtimes_\gamma x)=xu$.
On three initial vectors the canonical associator simply moves
parentheses. Thus the triangle on $E,E,X$, followed by $\ell_X$,
gives $(xy)u=x(yu)$. Taking $X=E$ proves associativity. The spanning
assertion following \eqref{u:levels} gives $A^2=A$ and $AU=U$,
where products of subspaces denote their linear spans. If $A=0$,
then every $U$ and hence every $X$ would vanish.

To obtain an identity element, write a column $v$ of basis vectors
of $A$ as $v=Mv$ with entries of $M$ in $A$, using $A^2=A$.
In the algebra with an identity adjoined, multiplication by the
adjugate of $1-M$ gives $\det(1-M)v=0$. This determinant has the
form $1-e$ with $e\in A$. Thus $ex=x$ on $A$ and $eu=u$ on $U$
by $AU=U$. Now a relation $\sum_j\partial^j u_j=0$ in $X$ yields
\[
 0=\rho_X\left(\left(\sum_j\partial^j u_j\right)
                  \boxtimes_\gamma e\right)
   =\sum_j(-\gamma)^j u_j.
\]
All $u_j$ vanish. Along with \eqref{u:levels} this gives the
filtered free presentation, including the inverse filtration bound.

Write $P_a^U(z,\lambda)$ for the action on $U$ with $z$ in place
of $\partial$. Jacobi for the intertwining operator of $\ell_X$ gives
\begin{equation}\label{u:unit-action}
 P_a^U(z,\lambda)(xu)
  =\big(P_a^A(-\gamma-\lambda,\lambda)x\big)u
     +xP_a^U(z+\gamma,\lambda)u .
\end{equation}
Set $x=e$ and differentiate in $\gamma$. The two first arguments
$-\gamma-\lambda$ and $z+\gamma$ are independent over $\C[\lambda]$.
For $U=A$, $u=e$, we obtain that the derivative in $z$ of
$P_a^A(z,\lambda)e$ is independent of $z$. Denote it by
$b_a(\lambda)$. For arbitrary $U,u$ the same differentiated
identity gives $\frac{d}{dz}P_a^U(z,\lambda)u=b_a(\lambda)u$.
Subtracting $(z+\lambda)B_a^U$ defines $C_a^U$.
Substitution in \eqref{u:unit-action} now gives
\eqref{u:connection} with $D_a=C_a^A$. In particular the
coefficients of $D_a$ are derivations.

The assignments are linear and have the required translation law.
The coefficient of $\partial$ in the action on $A$ occupies level two,
so the mode bound gives $\deg b_a\le s-2$ for $a\in F_sR$ by
evaluation at $e$. The part without $\partial$ has degree at most
$s-1$ on each $U$, proving \eqref{u:degrees}. Comparing the
coefficients of $t$ and $1$ in the Jacobi computation of
Lemma~\ref{u:balance} gives \eqref{u:b} on the faithful regular
module $A$ and \eqref{u:c} on every $U$.

It remains to prove $A_0=A$. Lemma~\ref{u:balance} for $U=V=A$
identifies the initial map of $\ell_E$ with multiplication
$A\otimes_{A_0}A\to A$, so this multiplication is an isomorphism.
For any maximal ideal $\mathfrak m$ of $A_0$ the residue field is
$\C$, since it is a finite-dimensional field extension of $\C$.
Reducing the isomorphism modulo $\mathfrak m$ gives
$B\otimes_\C B\simeq B$ for $B=A/\mathfrak m A$.
Hence $\dim_\C B\le1$ and the image of $A_0$ spans $B$, also when
$B=0$. Consequently $L=A/A_0$ satisfies $L=\mathfrak m L$ for
every maximal ideal. If $L\ne0$, a proper $A_0$-submodule of
largest dimension gives a simple quotient. Any nonzero vector of
this quotient generates it, with annihilator a maximal ideal
$\mathfrak m$, contradicting $L=\mathfrak m L$. This proves
differential generation and finishes the proof by
\eqref{u:tensor}.
\end{proof}

\begin{remark}[Conformal identities and tensor units]\label{u:identity}
Transporting the polynomial of $\ell_E$ to $H\otimes A$ gives the
commutative associative current conformal algebra
\[
 (P(\partial)x)\circ_\gamma(Q(\partial)y)
          =P(-\gamma)Q(\partial+\gamma)xy .
\]
The substitution $\gamma\mapsto-\partial-\gamma$ interchanges the
two factors. For a third entry $S(\partial)z$ the two associative
products with leaf parameters $\gamma,\mu$ both give
$P(-\gamma)Q(-\mu)S(\partial+\gamma+\mu)xyz$.
In particular $e=1_A$ satisfies $e\circ_0 u=u$ and
$e\circ_\gamma e=e$. These are the conformal identity conditions
of \cite[Definition~3.1]{Retakh}. Equivariance \eqref{u:unit-action}
is the conformal derivation rule for the action on this algebra.

For $R=0$ take instead the same current formula on
$H\otimes A$ for $A=\C[\epsilon]/(\epsilon^2)$ in basis degree one.
The conformal identity still exists. But $b=D=0$ gives $A_0=\C$
in Lemma~\ref{u:balance}, so the filtered tensor square is free
of rank four and cannot be isomorphic to this rank-two module.
Thus the conformal identity condition alone does not imply the
unit isomorphism, even for a commutative algebra with a basis
filtration.
\end{remark}

\subsection{The largest sector with prescribed unit}

For admissible $(A,b,D)$, denote by $\mathcal U(A,b,D)$ the full
replete subcategory on the modules $\mathsf X(U)$ of
Definition~\ref{u:data} with action \eqref{u:affine}. We abbreviate
this to $\mathcal U(A)$ when the other data are understood.

\begin{theorem}[Converse and classification]\label{t:sector}
The category $\mathcal U(A)$ is an abelian unital sector with unit
$\mathsf X(A)$. Taking the initial level is a symmetric monoidal equivalence
with the category of modules $(U,C^U)$, with $A$-linear maps
intertwining the $C_a$ and tensor product over $A$ as in
Lemma~\ref{u:balance}. Every morphism in $\mathcal U(A)$ is strict.
The unital sectors with these unit data are exactly the full replete
subcategories of $\mathcal U(A)$ containing $\mathsf X(A)$ and closed under
the tensor product, with the induced unit structure up to isomorphism.
\end{theorem}

\begin{proof}
The objects belong to $\mathcal S_{\mathrm{frk}}$ by their basis
filtrations. A filtered $H$-linear map $\mathsf X(U)\to \mathsf X(V)$ is the
extension of a linear map $f\colon U\to V$. Comparing coefficients
of $\partial$ in \eqref{u:affine}, then the remaining coefficients,
gives the morphism conditions
\[
 f B_a^U=B_a^V f,\qquad f C_a^U=C_a^V f.
\]
The $x\in A$ whose actions are intertwined by $f$ form a unital
subalgebra. For such $x$, equation \eqref{u:connection} expresses
multiplication by $D_ax$ as the commutator of $C_a$ with multiplication
by $x$, so $f$ intertwines each of its coefficients as well.
Differential generation gives $A$-linearity. Conversely, $A$-linearity
and the second condition suffice. The same argument with the identity
map proves uniqueness of the $A$-action on a given initial level
with the prescribed data. This also transports the description to
isomorphic filtered objects independently of any choice of basis.
The degree filtration makes every such extension strict.

Finite direct sums, kernels and cokernels of these maps carry the
induced operators, which satisfy the same identities and bounds.
The resulting coimage-to-image map is bijective and its inverse
intertwines the operators. This proves abelianity. The product is
given by Lemma~\ref{u:balance}. Its associativity and symmetry maps
on generators are the ordinary maps for $\otimes_A$. The maps
$A\otimes_A U\to U$ and $U\otimes_A A\to U$ given by the action are
isomorphisms with inverses inserting $1_A$. They intertwine the
operators by \eqref{u:connection}, and are natural by $A$-linearity.
The two maps of the triangle agree by
$xu\otimes_A v=u\otimes_A xv$. The unitors agree on $A$ and
are interchanged by symmetry. These identities on initial levels
extend over $H$, giving the asserted equivalence. Restricting the
unitors works on every subcategory specified in the theorem.
Theorem~\ref{t:unit} proves the converse.
\end{proof}

The inclusion of one sector in another need not preserve the
unit. The following criterion describes exactly when this happens
for the categories just constructed.

\begin{proposition}[Inclusions of sectors]\label{u:inclusion}
Let $(A,b,D)$ and $(B,b',D')$ be admissible. The following conditions
are equivalent.
\begin{enumerate}
\item $\mathcal U(B)\subseteq\mathcal U(A)$ as full subcategories.
\item $\mathsf X(B)$ belongs to $\mathcal U(A)$.
\item There is a unital $\C$-algebra map $\phi\colon A\to B$ with
$\phi(b_a)=b'_a$ and $\phi D_a=D'_a\phi$ for all $a$.
\end{enumerate}
Such a map is unique and surjective. Equality of the sectors is
equivalent to isomorphism of the data. In particular the isomorphism
class of the filtered unit object determines the largest sector
admitting that unit.
\end{proposition}

\begin{proof}
The first condition implies the second. Under the second condition,
write $m_x$ for the action of $x\in A$ on $B$. Comparison in
\eqref{u:affine} shows that $m_{b_a}$ is multiplication by $b'_a$
in $B$ and that the connection is $D'_a$. The elements $x$ for
which $m_x$ is a multiplication in $B$ form a unital subalgebra.
If $m_x$ is multiplication by $y$, then
$m_{D_a x}=[D'_a,m_x]$ is multiplication by $D'_a y$.
Differential generation gives this property for all $x$.
The map $\phi(x)=m_x(1_B)$ therefore satisfies the third condition.
Its image contains the coefficients of $b'$ and is stable under
the coefficients of $D'$, so is all of $B$. Two such maps agree
on a unital subalgebra stable under $D$ and containing the
coefficients of $b$, hence agree everywhere.

Conversely, restriction along $\phi$ makes every module for the
second data a module for the first with exactly the same filtered
action. Surjectivity gives $U\otimes_A V=U\otimes_B V$ canonically
on these modules. Mutual inclusions give inverse maps by uniqueness.
If the filtered units are isomorphic, repleteness gives membership
in both directions. When $\phi$ is an isomorphism, $H\otimes\phi$
identifies the unitors since both act on generators by multiplication
and the action after restriction is unique.
\end{proof}

\begin{corollary}[A rank-one unit test]
Let $U,V$\label{u:rank} be nonzero finite-dimensional vector spaces. Give
$\mathsf X(U),\mathsf X(V)$ filtered conformal actions with the
degree-one basis filtrations above. The following are equivalent.
\begin{enumerate}
\item $\rank(\mathsf X(U)\boxtimes \mathsf X(V))=\dim_\C U\,\dim_\C V$.
\item For every $a\in R$ the two action matrices are affine in
$\partial$ with the same scalar slope $b_a(\lambda)$.
\item The two objects belong to a common unital sector with unit
of $H$-rank one.
\end{enumerate}
If the action matrices are affine with scalar slopes that differ
for some $a$, the product is zero.
\end{corollary}

\begin{proof}
By the translation identities the constant products give a surjection
from $H\otimes U\otimes V$ onto the product. Full rank
forces its kernel to vanish, as any nonzero vector in the free
source survives localization. Thus Jacobi makes
\[
 P_a^U(-\gamma-\lambda,\lambda)\otimes\id+
 \id\otimes P_a^V(\partial+\gamma,\lambda)
\]
independent of $\gamma$. Differentiating equates the two first
derivatives acting in different factors, at independent arguments.
In bases, comparison of off-diagonal entries forces both derivatives
to be diagonal. Equality at each pair of diagonal entries makes
them a common scalar independent of both first arguments.
Subtract $(\partial+\lambda)b_a$ from each action. The calculation
in Lemma~\ref{u:balance} gives \eqref{u:b} with $D=0$ by faithfulness
of the scalar action on $U\ne0$, and \eqref{u:c} on both modules.
The bounds and translation laws follow from the two actions as in
Theorem~\ref{t:unit}. Thus Theorem~\ref{t:sector} applies with
$A=\C$. Conversely a rank-one unit has $A=\C$ by
Theorem~\ref{t:unit}, so \eqref{u:tensor} gives full rank.
For differing slopes the coefficient of $\gamma$ in Jacobi
annihilates each constant product by a nonzero scalar polynomial
in $\lambda$. Each product must vanish.
\end{proof}

\section{Internal duality and rigidity}\label{sec:rigidity}

We first work in $\mathcal U(A)=\mathcal U(A,b,D)$ for admissible
data. Write $E=\mathsf X(A)$, $X=\mathsf X(U)$ and $Y=\mathsf X(V)$. By
Theorem~\ref{t:sector} it suffices to construct morphisms and
check their identities on the initial levels. We take the evaluation
of a dual $X^\vee$ in the order $X\boxtimes X^\vee\to E$ and the
coevaluation in the order $E\to X^\vee\boxtimes X$.

\begin{theorem}[Internal Hom and dualizability]\label{t:rigidity}
The sector $\mathcal U(A)$ is closed. Its internal Hom is
\begin{equation}\label{r:hom}
 [X,Y]=\mathsf X(\Hom_A(U,V)),\qquad
 (C_a f)(u)=C_a^V(f(u))-f(C_a^Uu).
\end{equation}
The object $X$ is dualizable precisely when $U$ is projective over
$A$, in which case $X^\vee=[X,E]$. In a full replete tensor-closed
subcategory containing $E$ and $X$, the object $X$ is dualizable
if and only if $U$ is projective and $[X,E]$ belongs to the subcategory.
\end{theorem}

\begin{proof}
For $f\in\Hom_A(U,V)$, the two terms with $D_a x$ in
$(C_af)(xu)$ cancel, so every coefficient of $C_a f$ is $A$-linear.
Replacing $f$ by $xf$ gives $C_a(xf)=(D_ax)f+x C_af$.
The commutator acting on $f$ is
$[C_a^V,C_d^V]f-f[C_a^U,C_d^U]$, since the terms with one action on
each side cancel. Applying \eqref{u:c} and using $fB_a^U=B_a^V f$
and $fB_d^U=B_d^V f$ gives \eqref{u:c} for \eqref{r:hom}.
The translation law and degree bounds are inherited term by term.
For a third module $(T,C^T)$ the correspondence
$g\mapsto (t\mapsto (u\mapsto g(t\otimes_A u)))$ between
$A$-linear maps $T\otimes_A U\to V$ and $T\to\Hom_A(U,V)$ is
invertible by evaluation. The equation
\[
 C_a^V g(t\otimes_A u)
   =g(C_a^T t\otimes_A u)+g(t\otimes_A C_a^Uu)
\]
is exactly the intertwining condition on the curried map.
The correspondence commutes with precomposition and postcomposition,
proving the adjunction within this sector.

Suppose $\mathsf X(V)$ is a dual for $X$. Let $q(u,v)\in A$ denote the
evaluation and write the coevaluation of $1_A$ as
$\sum_i v_i\otimes_A u_i$. The triangles give
\begin{equation}\label{r:triangles}
 u=\sum_i q(u,v_i)u_i,\qquad v=\sum_i q(u_i,v)v_i.
\end{equation}
Set $f_i(u)=q(u,v_i)$. The first identity splits the map from the
finite free $A$-module with generators sent to the $u_i$ by the
coordinate map $u\mapsto(f_i(u))_i$. Hence $U$ is projective.
The map $v\mapsto q(-,v)$ is an isomorphism onto $\Hom_A(U,A)$
with inverse $f\mapsto\sum_i f(u_i)v_i$ by both identities.
Equivariance of $q$ makes it an isomorphism for \eqref{r:hom}.

Conversely, a finite generating family of a projective $U$ gives
a split surjection $A^m\to U$. Taking images of basis vectors and
coordinates of the splitting gives $u_i$ and $f_i\in U^*=
\Hom_A(U,A)$ such that $u=\sum_i f_i(u)u_i$.
Evaluation $u\otimes_A f\mapsto f(u)$ is a morphism by
\eqref{r:hom}. The map
\[
 U^*\otimes_A U\longrightarrow\End_A(U),\qquad
 f\otimes_A u\longmapsto (v\mapsto f(v)u)
\]
has inverse $T\mapsto\sum_i f_i\otimes_A T(u_i)$, by the
displayed expansion and its consequence $f=\sum_i f(u_i)f_i$.
It intertwines the actions because
\[
 C_a^U(f(v)u)-f(C_a^Uv)u=(C_af)(v)u+f(v)C_a^Uu .
\]
The identity endomorphism is killed by the commutator connection,
so the $A$-linear map $1_A\mapsto\sum_i f_i\otimes_A u_i$ is a
morphism by \eqref{u:connection}. The two expansions give precisely
the triangles. Fullness and repleteness now give the assertion for
a smaller sector, using the isomorphism forced by \eqref{r:triangles}.
\end{proof}

\begin{proposition}\label{r:ambient}
The internal Hom of $\mathcal U(A)$ agrees with the restriction
of the internal Hom on $\mathcal S$. More precisely, for
$Z=\Chom_{\rm filt}(X,Y)$ one has $[X,Y]\simeq\Delta Z$ naturally.
\end{proposition}

\begin{proof}
By the two basis filtrations $F_1Z=\Hom_\C(U,V)$, using constant
values on $U$ and the conformal translation law. Put $L=F_1\Delta Z$.
By Theorem~\ref{a:finite}, $L$ is the largest subspace of $F_1Z$
whose $H$-span is stable under the modes. On $U$ the action
\eqref{eq:hom-action} has the form
\[
 (a_\lambda f)_\gamma
  =(\partial_Y+\lambda)(B_a^V f-f B_a^U)
       +(\lambda-\gamma)f B_a^U+C_a^Vf-fC_a^U .
\]
Indeed $f_{\gamma-\lambda}$ replaces $\partial+\lambda$ on an
input by $\partial_Y+\gamma$. For $f\in L$, the restriction on
the left lies in $L[\gamma,\lambda]$, since translation on $Z$
acts by $-\gamma$. The coefficient of $\partial_Y$ must vanish by
freeness of $Y$. The linear coefficient of $\gamma$ then puts the
coefficients of $fB_a^U$ in $L$, and the constant coefficient puts
those of $C_a^V f-fC_a^U$ in $L$.

The $x\in A$ whose multiplications are intertwined by every $f\in L$
form a unital subalgebra containing the coefficients of $b$.
Using this property for both $f$ and $C_a^V f-fC_a^U$ gives
\[
 (D_a x)f(u)-f((D_a x)u)
  =(C_a^V f-fC_a^U)(xu)-x(C_a^V f-fC_a^U)(u)=0 .
\]
Hence differential generation implies $L\subseteq\Hom_A(U,V)$.
Conversely, for $A$-linear $f$ the action formula above is
\eqref{u:affine} for the connection \eqref{r:hom}, with
$\partial=-\gamma$. Thus $H\Hom_A(U,V)$ is stable, proving the
opposite inclusion. Formula~\eqref{a:basis} identifies the
filtrations, and the identification by restriction commutes with
precomposition and postcomposition.
\end{proof}

\subsection{When the entire sector is rigid}

Call $A$ reduced if it has no nonzero nilpotent elements. Put
$A^D=\{x\in A\mid D_a(\lambda)x=0\text{ for every }a\in R\}$.

\begin{theorem}\label{r:structure}
In $\mathcal U(A)$ one has $\End(E)\simeq A^D$. The following
conditions are equivalent.
\begin{enumerate}
\item Every object of $\mathcal U(A)$ is dualizable.
\item The tensor product is exact in each variable.
\item $A$ is reduced.
\end{enumerate}
In this case $A\simeq\C^r$ for some $r\ge1$ and $D=0$.
The sector is a product of $r$ sectors with pairwise distinct
scalar slopes. For arbitrary admissible data the following are
equivalent in $\mathcal U(A)$.
\begin{enumerate}
\item The unit is simple.
\item The sector is rigid and $\End(E)=\C$.
\item The unit has $H$-rank one.
\end{enumerate}
These are precisely the cases in which $\mathcal U(A)$ is a
tensor category in the sense of \cite[Definition~4.1.1]{EGNO}.
\end{theorem}

\begin{proof}
An $A$-endomorphism of $A$ is multiplication by its value at $1_A$.
It commutes with the $D_a$ precisely when this value lies in $A^D$.
Let $J$ be the ideal of nilpotents. It is an ideal by the binomial
formula and commutativity, and is nilpotent since a finite vector
space basis consists of nilpotents. Indeed, in a sufficiently long
monomial some basis vector occurs at least as often as its index
of nilpotence. For any derivation $\delta$ and $x^n=0$, applying
$\delta^n$ to $x^n$ gives
$n!(\delta x)^n=0$ modulo $J$, since each other term contains an
undifferentiated $x$. This implies $\delta x\in J$.
Thus $J$ and $A/J$ carry the induced operators.

If every object is dualizable, $A/J$ is projective by
Theorem~\ref{t:rigidity}. An $A$-linear section of the quotient
would send $1+J$ to $1+y$ for $y\in J$, annihilated by $J$.
This element is a unit by the finite geometric series, so $J=0$.
If the tensor product is exact, tensor the inclusion $J\to A$
with $A/J$. The resulting map is zero with source $J/J^2$, by
$x\otimes(z+J)\mapsto xz+J^2$ with inverse
$x+J^2\mapsto x\otimes(1+J)$. Exactness implies $J=J^2$,
again forcing $J=0$ by nilpotence.

Suppose now $J=0$. The minimal polynomial of each multiplication
operator on $A$ has simple roots. Indeed, the product of its
distinct linear factors evaluated at the element is nilpotent,
so already zero. These commuting operators admit a common
eigenbasis by successively splitting into eigenspaces of the
multiplications by a basis of $A$. Each restriction to an invariant
subspace still has square-free minimal polynomial. In the common
basis the regular representation embeds $A$ in the diagonal
matrices of size $r=\dim_\C A$. Equality follows by dimension.
Every derivation kills each idempotent $e$, since
$(1-2e)\delta e=0$ and $(1-2e)^2=1$. Thus $D=0$.
The coordinate idempotents split each $U$ into $r$ vector spaces
preserved by the $C_a^U$. The actions and all the defining equations
hold coordinatewise. Tensor products are taken separately on these
spaces since tensors from different coordinates vanish by balance.
This proves the product description, exactness and projectivity of
all modules, as each coordinate module is a sum of copies of a
direct summand of $A$. Two coordinates cannot have equal slopes
for all $a$, since then the coefficients of $b$ could not generate
$\C^r$.

If $E$ is simple, its proper subobject $\mathsf X(J)$ must vanish,
so the preceding splitting applies. More than one coordinate
would give a proper nonzero subobject. Rigidity together with
$\End(E)=\C$ likewise forces $r=1$, since then $A^D=\C^r$.
Conversely $\rank E=1$ gives $A=\C$ and all of these properties.
Finally $\mathcal U(A)$ is $\C$-linear abelian with finite-dimensional
morphism spaces by Theorem~\ref{t:sector}. It has finite length
objects since proper subobjects strictly decrease the dimension of
the initial level. Its tensor product is bilinear and, in the rigid
case, exact in each variable. Together with the condition on
$\End(E)$ this gives the last assertion.
\end{proof}

\filbreak
\subsection{The conformal dual inside the sector}

In a symmetric closed category an object $K$ is \emph{dualizing}
if the natural maps $X\to[[X,K],K]$ induced by evaluation are
isomorphisms. The target of the following evaluation belongs to
the sector even when some objects have no categorical dual.

\begin{theorem}[A dualizing object]\label{r:dualizing}
In $\mathcal U(A)$ the filtered conformal dual $X_1^*$ belongs to
the sector, and $K=E_1^*$ is dualizing. There is a natural
identification $X_1^*\simeq[X,K]$. In the ambient category
$\mathcal C_1$ the scalar evaluation of Theorem~\ref{t:eval}
factors as
\begin{equation}\label{r:factor}
 X\boxtimes X_1^*\ \simeq\ X\boxtimes[X,K]
     \xrightarrow{\ \ev\ } K
     \xrightarrow{\ \pi\ }\mathbf1_1 .
\end{equation}
Here $F_1K=\Hom_\C(A,\C)$ and
$\pi(P(\partial)f)=P(0)f(1_A)\mathbf1$.
For a dualizable $X$ one also has
$X_1^*\simeq X^\vee\boxtimes K$.
\end{theorem}

\begin{proof}
Write $U^\dagger=\Hom_\C(U,\C)$ with the $A$-action
$(xf)(u)=f(xu)$. View $f$ as a constant conformal functional
on $U$, extended by $f_\mu(P(\partial)u)=P(\mu)f(u)$.
An arbitrary conformal functional on $X$ is specified by polynomial
values on a finite basis of $U$. By \eqref{d:level}, level $i$ means degree at most $i-1$ on $U$.
Since translation of a functional multiplies its values by $-\mu$,
the filtered space is $\mathsf X(U^\dagger)$. With $t$ denoting
transpose, its action on generators is
\begin{align}
 a_\lambda f
   &=\partial(B_a^U)^t f-(C_a^U)^t f,\notag\\
 C_a^{U^\dagger}&=-(C_a^U)^t-\lambda(B_a^U)^t .
      \label{r:transpose}
\end{align}
Indeed $-f_{\mu-\lambda}(a_\lambda u)$ equals
$-\mu f(B_a^Uu)-f(C_a^Uu)$. The commutator of the operator in the second
line with multiplication by $x$ is multiplication by $D_a x$,
by transposing \eqref{u:connection}. The bound follows from
\eqref{u:degrees}, and the conformal module identity gives
\eqref{u:c} by the constant coefficient calculation of
Lemma~\ref{u:balance}. This proves membership.

The $A$-linear identification
\[
 U^\dagger\longrightarrow\Hom_A(U,A^\dagger),\qquad
 f\longmapsto\widehat f,\qquad \widehat f(u)(x)=f(xu)
\]
has inverse $g\mapsto(u\mapsto g(u)(1_A))$. For the connection in
\eqref{r:hom}, evaluation at $u,x$ gives
\[
 (C_a\widehat f)(u)(x)
   =-f((D_ax)u)-\lambda f(b_a xu)-f(xC_a^Uu)
   =(C_a^{U^\dagger} f)(xu).
\]
Hence the identification intertwines the operators. It is natural
under precomposition. On initial levels the canonical map to the
double internal dual sends $u$ to the functional $f\mapsto f(u)$,
an isomorphism by finite dimension. This is the bidual map of
Theorem~\ref{d:bidual} at $s=1$ on generators. Its $H$-linear extension and
inverse preserve the basis filtrations. This proves the dualizing
property.

The map $\pi$ is filtered and $H$-linear. On $A^\dagger$ the
$\partial$ term of \eqref{r:transpose} maps to zero under $\pi$,
and the other term vanishes at $1_A$ because $D_a1_A=0$.
Thus $\pi$ is an ambient morphism. On $u,f$ the composite in
\eqref{r:factor} evaluates $\widehat f(u)$ at $1_A$, giving
$f(u)\mathbf1$. On $P(\partial)u,Q(\partial)f$ it gives
$P(-\gamma)Q(\gamma)f(u)\mathbf1$, precisely the scalar evaluation.
Finally, for projective $U$ the morphism
$\Hom_A(U,A)\otimes_A A^\dagger\to\Hom_A(U,A^\dagger)$ sends
$g\otimes_A h$ to $u\mapsto g(u)h$. It intertwines the operators
by \eqref{u:connection} and \eqref{r:hom}. For the dual basis
$(u_i,f_i)$ in the proof of Theorem~\ref{t:rigidity}, the inverse
sends $T$ to $\sum_i f_i\otimes_A T(u_i)$, as follows by expanding
$u$ and $g$ in that basis.
\end{proof}

\subsubsection*{The reverse scalar map}
For any $0\ne X\in\mathcal U(A)$ the scalar pairing is a strict
surjection by Theorem~\ref{t:eval}, since $F_1 X_1^*$ is the
nonzero vector space dual of $F_1X$. Yet
\[
 \Hom_R(\mathbf1_1,X\boxtimes X_1^*)=0 .
\]
Indeed $X\boxtimes X_1^*$ belongs to the sector and is free over
$H$, so \eqref{d:reverse} applies. This also holds when $X$ is
dualizable. Its coevaluation has source $E$, whose translation
is injective.

\begin{corollary}\label{r:frob}
An isomorphism $E\simeq K$ exists exactly when some linear functional
$\ell\colon A\to\C$ makes $(x,y)\mapsto\ell(xy)$ nondegenerate and
satisfies
\begin{equation}\label{r:invariant}
 \ell(D_a x+\lambda b_a x)=0 \quad(a\in R,\ x\in A).
\end{equation}
For such a choice and dualizable $X$, scalar evaluation is the
categorical evaluation followed by
$P(\partial)x\mapsto P(0)\ell(x)\mathbf1$, after identifying
$X^\vee$ with $X_1^*$.
\end{corollary}

\begin{proof}
An $A$-linear map $A\to A^\dagger$ has the form $x\mapsto x\ell$.
It is invertible exactly for a nondegenerate pairing as above.
By \eqref{u:connection}, equivariance amounts to annihilation of
$\ell$ by $C_a^{A^\dagger}$, which is \eqref{r:invariant} by
\eqref{r:transpose}. Postcomposition with this isomorphism
identifies the evaluations into $E$ and $K$, and \eqref{r:factor}
gives the formula.
\end{proof}

In particular, when $A=\C$ the actions on the two duals, in the
same dual basis, are
\[
 \begin{array}{ll}
 X^\vee & (\partial+\lambda)b_a\id-(C_a^U)^t,\\[2pt]
 X_1^*  & \partial b_a\id-(C_a^U)^t .
 \end{array}
\]
For $U\ne0$ a filtered isomorphism must be induced by a constant
change of basis. The traces differ by $\lambda b_a\dim_\C U$, so
an isomorphism exists exactly when all $b_a$ vanish.

\subsection{Currents}

Let $\mathfrak g$ be a finite-dimensional Lie algebra and
$R=\Cur\mathfrak g=H\otimes\mathfrak g$, with
$[a_\lambda d]=[a,d]$ and $\mathfrak g$ in degree one.
Equation \eqref{u:degrees} forces $b_a=0$ on $\mathfrak g$, hence
on $R$. Every derivation kills scalars, so differential generation
forces $A=\C$ and $D=0$. On $\mathfrak g$ the operators $C_a^U$
are constant in $\lambda$ and \eqref{u:c} is precisely the
representation identity. Conversely each finite-dimensional
representation satisfies these conditions on extending from
$\mathfrak g$ by the translation law. This recovers the diagonal
product of \cite[Theorem~9.1]{I} and the normalized current sector of
\cite[Proposition~6.10]{II}. It also shows that every unital sector
in $\mathcal S_{\mathrm{frk}}$ is contained in this one for this $R$.
With $E=Hc$ the trivial current module, $X^\vee=X_1^*$ on the
ordinary dual basis. Taking $\ell(1)=1$ in Corollary~\ref{r:frob}
gives scalar evaluation by the quotient $P(\partial)c\mapsto
P(0)\mathbf1$ of $E$.

For the one-dimensional abelian Lie algebra $\C a$, take the full
replete subcategory on finite sums of weights $m\in\Z_{\ge0}$,
with $a_\lambda u=mu$ on a generator of weight $m$. Products add
weights and the unit has weight zero. The weight-one object has
no dual in this sector, since its product with any object of
the sector admits only the zero map to weight zero. In this case
the obstruction is the absence of the weight $-1$ object.

\subsection{All Virasoro unit data}

Take $R=\Vir=HL$, $[L_\lambda L]=(\partial+2\lambda)L$ and
$\deg L=2$. The degree bounds give $b_L=b\in A$ and
$D_L(\lambda)=P+\lambda Q$ for two derivations $P,Q$ of $A$.

\begin{theorem}[Virasoro units]\label{r:vir-units}
Up to isomorphism, the admissible data for $\Vir$ consist of one
or both of the following factors, each occurring at most once.
\begin{enumerate}
\item $A=\C$, $b=0$ and $P=Q=0$.
\item $A=\C\oplus V$ with $V^2=0$, $b=1+\epsilon$ for
$\epsilon\in V$, and $P,Q$ vanishing on scalars. On $V$ one has
$Q=-\id$ and $P$ is any endomorphism with cyclic vector $\epsilon$,
meaning $V=\spanC\{P^j\epsilon\mid j\ge0\}$. This includes $V=0$.
\end{enumerate}
When both factors occur the algebra and operators are their direct
product. The splitting is intrinsic. The second factor is classified
by a monic polynomial $p\in\C[t]$, with
$V=\C[t]/(p)$ as a vector space, $P$ acting by $t$ and
$\epsilon$ the class of $1$. Here $p=1$ gives $V=0$.
\end{theorem}

\begin{proof}
The bracket on $L,L$ contributes the factor $\lambda-\mu$ at
parameter $\lambda+\mu$. In \eqref{u:b} the right side becomes
$(\lambda-\mu)(Qb+b^2)$. In \eqref{u:c} on $A$ it becomes
\[
 (\lambda-\mu)([Q,P]+bP)+(\lambda^2-\mu^2)bQ .
\]
Thus the equations are exactly
\begin{equation}\label{r:vir-eq}
 Qb=b-b^2,\qquad Q=bQ,\qquad [Q,P]=(1-b)P.
\end{equation}
These identities on $L,L$ suffice. Replacing the first or the
second argument by its derivative multiplies both sides of
\eqref{u:b} and \eqref{u:c} by $-\lambda$ or $-\mu$, respectively.

Applying $(1-b)Q=0$ to $b$ gives $b(1-b)^2=0$. Hence
$e_0=(1-b)^2$ is idempotent, $be_0=0$, and $e_1=1-e_0$ is the
complementary idempotent. Both are killed by $P,Q$ as in the
proof of Theorem~\ref{r:structure}. Thus $A=e_0A\times e_1A$
with componentwise data, omitting zero factors. Each projection
inherits differential generation, since the inverse image of
a stable unital subalgebra containing the projected slope is
stable and contains $b$. On $e_0A$, equations \eqref{r:vir-eq}
give first $Q=0$ and then $P=0$, so generation gives the first
factor if it occurs.

Use $1$ for the identity of $e_1A$ when this factor occurs.
Here $b=1+\epsilon$ with $\epsilon^2=0$. Thus
\[
 Q\epsilon=-\epsilon,\qquad \epsilon Q=0,\qquad
 [Q,P]=-\epsilon P .
\]
Set $v_j=P^j\epsilon$. We claim $Qv_j=-v_j$ and
$\epsilon v_j=0$ for every $j\ge0$. These hold at $j=0$.
Given $Qv_j=-v_j$, the commutator gives
$Qv_{j+1}=-(1+\epsilon)v_{j+1}$. Multiplication by $\epsilon$
and $\epsilon Q=0$ give $\epsilon v_{j+1}=0$, proving the claim.
It follows that $v_i v_j=0$ for every $i,j$. Indeed this holds
for $i=0$ and all $j$, and applying $P$ to $v_i v_j=0$ gives
$v_{i+1}v_j=-v_iv_{j+1}=0$ at each induction step. The span $V$
of the $v_j$ therefore has square zero and meets the scalars
trivially. The subalgebra $\C\oplus V$ contains $b$ and is stable
under $P,Q$, so equals the whole factor.

Conversely, with the stated square-zero multiplication, every
endomorphism of $V$ extended by zero on scalars is a derivation.
One has $Qb=-\epsilon=b-b^2$, $bQ=Q$ and
$[Q,P]=0=(1-b)P$. The first factor satisfies \eqref{r:vir-eq}
as well. Cyclicity gives differential generation in the second
factor, and in a product the two idempotents are polynomials in
$b$, so generation holds there too. The translation laws extend
these data to $HL$ and preserve the bounds since the degree of
$\partial^j L$ is $2+j$. Theorems~\ref{t:unit} and~\ref{t:sector}
now give all units and realize each one.

Both factors are determined by the displayed idempotents. On the
second factor the surjection $\C[t]\to V$, $f\mapsto f(P)\epsilon$,
has kernel a nonzero ideal by finite dimension. Its monic polynomial
of least degree generates the ideal by division. It is invariant
under isomorphisms of the data, which preserve $P$ and $\epsilon$.
Equal polynomials give an isomorphism by identifying the cyclic
modules and extending by the identity on scalars.
\end{proof}

\begin{corollary}\label{r:no-largest}
For $\Vir$ there is no inclusion-maximal unital sector in
$\mathcal S_{\mathrm{frk}}$ when the unit may change.
\end{corollary}

\begin{proof}
Every sector lies in some $\mathcal U(A)$. If the second factor
occurs, replace $p$ by $tp$ in Theorem~\ref{r:vir-units}. Reduction
modulo $p$ gives a surjection from the new algebra to the old one,
preserving the data and acting identically on any first factor.
If only the first factor occurs, adjoin the second factor with
$p=1$ and use projection. In both cases the new algebra has larger
dimension, so Proposition~\ref{u:inclusion} gives a strict inclusion
of the associated sectors.
\end{proof}

\begin{example}[The scalar Virasoro slopes]\label{r:vir-scalar}
For $A=\C$ and $b=0$, writing $C_L^U=S+\lambda T$ in
\eqref{u:c} gives $T=0$ and then $S=0$. For $A=\C$ and $b=1$
the same equation gives $[T,S]=0$, with action
\[
 L_\lambda u=\partial u+Su+\lambda(\id+T)u.
\]
These are exactly the normalized objects of $\mathcal B_{\mathrm D}$
in \cite[Proposition~7.7 and Corollary~7.8]{II}. Indeed, in that
class the basis filtration and \eqref{eq:D} put all basis vectors
at the anchor. Preservation of the initial level by
$L_{(0)}-\partial$ gives the displayed zero mode, and the mode bound
leaves only $L_{(1)}$ in addition. Conversely the formula preserves
the levels under $L_{(0)}-\partial$ by sesquilinearity.
Taking $S=\alpha$ and $T=\Delta-1$ in dimension one gives
$M_{\Delta,\alpha}$, and the two duals are
\[
 M_{\Delta,\alpha}^{\vee}\simeq M_{2-\Delta,-\alpha},
 \qquad (M_{\Delta,\alpha})_1^*\simeq M_{1-\Delta,-\alpha}
\]
by \eqref{r:hom} and \eqref{r:transpose}. In this sector the unit
is $M_{1,0}$ and the dualizing object is $M_{0,0}$.
\end{example}

\begin{example}[A nonreduced unit]\label{r:nonreduced}
Use the second factor alone with $p=t$. Thus
\[
 A=\C[\epsilon]/(\epsilon^2),\qquad b=1+\epsilon,\qquad
 P=0,\qquad Q\epsilon=-\epsilon .
\]
This unit lies outside $\mathcal B_{\mathrm D}$ since
$(L_{(0)}-\partial)1_A=\partial\epsilon$ has level two.
One has $\End(E)=\C$, yet $A/(\epsilon)$ with its induced operators
is nonprojective. An $A$-linear section would have to lift $1$
to $1+c\epsilon$ annihilated by $\epsilon$, which is impossible.
Thus $\mathcal U(A)$ fails rigidity even though every underlying
$H$-module is free. In fact $K\simeq E$ here. The functional
$\ell(1)=-1$, $\ell(\epsilon)=1$ satisfies \eqref{r:invariant}
since $Qx+bx$ is a scalar multiple of $1+\epsilon$. Its pairing
has determinant $-1$ in this basis.

The full replete subcategory of finite direct sums of this same
$E$ is rigid. Indeed the product of sums distributes over the
summands and $[E^{\oplus m},E]\simeq E^{\oplus m}$ by
\eqref{r:hom}. Its morphisms are matrices over $\C$ because
$\End(E)=\C$, so it is equivalent to finite-dimensional complex
vector spaces. Thus the use of the whole sector $\mathcal U(A)$
in Theorem~\ref{r:structure} matters.
\end{example}

\subsection{The role of the rank of the unit}

The rank assumption on the unit and the one on the other objects
play different roles. The following extension concerns the product
and the unit. The contragredient bidual in infinite rank need not
have the finite-dimensional reflexivity used in
Theorem~\ref{r:dualizing}.

\begin{proposition}\label{r:arbitrary}
Let a nonzero full replete subcategory of $\mathcal S$ be closed
under the product and admit a unit $E$ of finite rank for the
canonical constraints. The reconstruction and the description of
the largest subcategory in Theorems~\ref{t:unit} and~\ref{t:sector}
hold with arbitrary $A$-modules $U$ in Definition~\ref{u:data},
keeping $A$ finite dimensional.
\end{proposition}
\begin{proof}
Apply Theorem~\ref{t:gen} to $E,E$ first. It gives finite dimension
of $A=F_1E$. Applied to $E,X$ it gives \eqref{u:levels},
so both inputs satisfy \eqref{eq:D}. Reapplying the theorem with
the original initial levels gives $AU=U$ for $U=F_1X$, regardless
of its dimension, and $A^2=A$ when $X=E$. The determinant argument
on $A$ then gives $e$ acting as the identity on $U$. In any relation
$\sum_j\partial^j u_j=0$ only finitely many entries occur, so
pairing with $e$ proves independence as in Theorem~\ref{t:unit}.
For $a\in F_sR$, the action on $U$ has coefficients in
$\bigoplus_{j=0}^{s-n-1}\partial^jU$ at order $n$, with a negative
upper limit giving zero. This bound is uniform on $U$. Consequently
$P_a^U$ in \eqref{u:unit-action} is a polynomial with coefficients
in $\End_\C U$ even now. Differentiation gives \eqref{u:affine} and
\eqref{u:connection}, and the proof of $A_0=A$ uses only the unit.
Conversely Lemma~\ref{u:balance} uses the bounds on the operators
and finite sums of simple tensors, both valid for arbitrary $U,V$.
Commutation with the $b_a$ and the $C_a$ forces morphisms to be
$A$-linear by differential generation. Thus the same balanced
product, unitors and triangle of Theorem~\ref{t:sector} apply to
all such modules, proving the assertion.
\end{proof}

\begin{example}[An infinite-rank unit]\label{r:infinite}
Let $R$ be the direct sum of copies $HL_i$ of $\Vir$ indexed by
positive integers, with $L_i$ in degree two. Take $E_i=He_i$ with
generator in degree one and
$(L_j)_\lambda e_i=\delta_{ij}(\partial+\lambda)e_i$.
Consider the full replete subcategory of arbitrary direct sums of
these modules. For $i\ne j$, a universal value
$w=e_i\boxtimes_\gamma e_j$ is constant, and equivariance for
$L_i$ gives $(L_i)_\lambda w=-\gamma w$, forcing $w=0$.
For $i=j$ both contributions give $(L_i)_\lambda w=(\partial+\lambda)w$,
and every other summand acts by zero. Taking $w=e_i$ realizes
this operator by the translation rules, so $E_i\boxtimes E_i\simeq E_i$.
There are no nonzero filtered morphisms $E_i\to E_j$ for $i\ne j$
by the action of $L_i$, and each $E_i$ has scalar endomorphisms.
The product therefore acts as ordinary tensor product at each index
by Proposition~\ref{p:exact}. The object $E=\bigoplus_i E_i$ is a
unit. Its unitors send each matching elementary pair to the
corresponding generator, and on a triple only matching indices
survive, for which the triangle holds on generators. Yet $F_1E$ has
multiplication $e_i e_j=\delta_{ij}e_i$ and has no identity, since
every element has finite support.
\end{example}

\filbreak
The example shows why the recovery of an identity from $A^2=A$
requires a hypothesis on $E$. The classification of units without
a rank bound on $E$, and the unit problem outside $\mathcal S$,
remain separate questions. Likewise Theorem~\ref{d:finitefamily}
settles existence for $gc_1$ without classifying dinatural families
for a general Lie conformal algebra.

\end{document}